\documentclass[11pt] {amsart}

\usepackage{graphicx} 
\usepackage{amsfonts,amsmath,amssymb,amsthm}
\usepackage{mathrsfs,mathtools}
\usepackage{bm}
\usepackage{tikz-cd,tikz}
\usepackage{todonotes} 
\usepackage{hyperref,cleveref}
\usepackage{xcolor}

\theoremstyle{plain}

\newtheorem{Theorem}{Theorem}[section]
\newtheorem{Lemma}[Theorem]{Lemma}
\newtheorem{Proposition}[Theorem]{Proposition}
\newtheorem{Corollary}[Theorem]{Corollary}

\newtheorem*{Claim}{Claim}

\theoremstyle{definition}
\newtheorem{Definition}{Definition}[section]
\newtheorem{Example}{Example}[section]
\newtheorem{Question}{Question}

\newtheorem{Remark}{Remark}
\newtheorem{Construction}{Construction}

\newcommand{\cC}{\mathcal{C}}

\newcommand{\cF}{\mathcal{F}}
\newcommand{\cG}{\mathcal{G}}

\newcommand{\cL}{\mathcal{L}}

\newcommand{\cQ}{\mathcal{Q}}
\newcommand{\cR}{\mathcal{R}}
\newcommand{\cS}{\mathcal{S}}

\DeclareMathOperator{\HH}{H}

\newcommand{\bfB}{\mathbf{B}}
\newcommand{\bfC}{\mathbf{C}}
\newcommand{\bfE}{\mathbf{E}}
\newcommand{\bfF}{\mathbf{F}}
\newcommand{\bfG}{\mathbf{G}}

\newcommand{\bfM}{\mathbf{M}}

\newcommand{\bfS}{\mathbf{S}}

\newcommand{\BSS}{\mathbf{BSS}}

\newcommand{\frakU}{\mathfrak{U}}

\newcommand{\RR}{\mathbb{R}}

\newcommand{\sfF}{\mathsf{F}}
\newcommand{\sfR}{{\mathsf{R}}}
\newcommand{\sfS}{{\mathsf{S}}}

\newcommand{\sfA}{\mathsf{A}}
\newcommand{\ideal}[1]{\langle#1\rangle}

\newcommand{\idealI}{{\mathsf{I}}}
\newcommand{\idealJ}{{\mathsf{J}}}

\newcommand{\sff}{\mathsf{f}}
\newcommand{\sfg}{\mathsf{g}}
\newcommand{\sfh}{\mathsf{h}}

\newcommand{\NN}{\mathbb{N}}

\DeclareMathOperator{\codim}{codim}

\newcommand{\rst}{\rho}

\newcommand{\Cech}{\v{C}ech}
\newcommand{\CechHH}{\check{\HH}}

\DeclareMathOperator{\identity}{id}

\DeclareMathOperator{\Gode}{Gode}

\DeclareMathOperator{\supp}{supp}
\DeclareMathOperator{\st}{st}
\DeclareMathOperator{\cone}{cone}

\DeclareMathOperator{\Span}{span}

\DeclareMathOperator{\im}{im}
\DeclareMathOperator{\coker}{coker}

\newcommand{\SSp}{\mathbb{S}} 

\numberwithin{equation}{section}
\title[A sheaf theory framework for splines]{A sheaf theory framework for spline spaces}

\author{Beihui Yuan}
\address{Beijing Institute of Mathematical Sciences and Applications, Beijing 101408, P.R. China.}
\email{beihuiyuan@bimsa.cn}

\keywords{Multivariate splines, spline sheaves, face posets, sheaf cohomology, Billera's complex, flasqueness, locally supported bases}

\subjclass[2020]{Primary 41A15; Secondary 55N30, 54B40}
\begin{document}
	
	\begin{abstract}
		We develop a sheaf-theoretic framework for studying how local smoothness conditions determine global spline spaces on finite cell complexes. We equip the face poset of a cell complex with the lower Alexandrov topology, so that the open sets are precisely the subcomplexes. For sheaves on this space, we give criteria for the existence of locally supported bases of global sections in terms of flasqueness, the property that every section over a subcomplex extends globally. We construct spline sheaves whose restriction maps encode compatibility conditions on faces of all dimensions and whose global sections recover the prescribed spline spaces. When the cell complex admits a suitable dual cell decomposition, we identify the cellular cochain complex of the spline sheaf with Billera’s complex after reversing degrees. We also give an algorithm for computing sheaf cohomology directly from the face poset and the restriction maps. It requires no dual cell decomposition and uses only finite-dimensional linear algebra at each fixed polynomial degree. As applications, we use cohomology with supports to interpret DiPasquale’s results on restriction and extension of planar splines and introduce refinement sheaves to recover Schenck and Sorokina’s results on split subdivisions.
	\end{abstract}
	\maketitle
	
	\section{Introduction}
	Splines are piecewise polynomial functions satisfying prescribed smoothness conditions across the interfaces of an underlying partition. Their ability to combine simple local representations with global regularity makes them fundamental objects in approximation theory and numerical analysis, with applications in geometric modeling, computer-aided design, and finite element methods. Beyond these applications, spline spaces exhibit a rich interplay among algebra, combinatorics, and geometry. Their structure depends not only on the polynomial degree and smoothness order, but also on the combinatorial and geometric properties of the underlying partition. Understanding how local smoothness conditions determine the global structure of spline spaces is therefore a central problem in spline theory.
	
	The algebraic study of multivariate splines was pioneered by Wang through the smoothing cofactor method \cite{wang1975}, which characterizes smoothness across adjacent cells by polynomial divisibility conditions. A fundamental development was made by Billera \cite{billera1988homology}, who introduced a homological approach to spline spaces by constructing a chain complex whose top homology recovers the corresponding spline space. This construction provides a systematic way to study global spline spaces through local algebraic data and has laid the foundation for subsequent developments in homological and commutative-algebraic methods. The approach was further developed by Schenck, Stillman, and others \cite{schenck1997family,schenck1997local,billera1991dimension,Rose-1995,mourrain2013homological,dipasquale2012shellability,dipasquale2014lattice}, leading to important results on spline dimensions and the algebraic structure of spline modules. However, the interpretation of these complexes in terms of spline spaces generally relies on certain geometric or combinatorial assumptions on the underlying complex. This raises the question of whether a more general local-to-global framework can be developed without imposing such restrictions.
	
	Sheaf theory provides a natural framework for addressing local-to-global problems. A sheaf organizes local data together with their compatibility under restriction, allowing global objects to be recovered from compatible local sections, while its cohomology captures the obstructions arising in this process. Sheaf-theoretic ideas have previously appeared in spline theory. Stiller \cite{stiller1983reflexive} related spline problems to reflexive sheaves on projective spaces, while Yuzvinsky \cite{yuzvinsky1992modules} developed a sheaf-theoretic approach to spline modules on polyhedral complexes. Schenck and Stiller \cite{schenck2002cohomology} subsequently employed sheaf cohomology and vanishing results to study spline dimensions. In a different direction, Clarke \cite{clarke2015quasisplines} introduced quasi-spline sheaves and investigated their moduli. This motivates a systematic sheaf-theoretic treatment of spline spaces that connects the classical homological constructions with general sheaf-theoretic principles.
	
	In this paper, we develop such a framework using sheaves on the face posets of cell complexes equipped with the lower Alexandrov topology. We first investigate general properties of sheaves on these spaces, independently of their applications to splines. In particular, we establish criteria relating flasqueness to the existence of locally supported bases for the space of global sections, thereby connecting the extension of local sections with the existence of local bases. We then construct spline sheaves as a special class of these sheaves, encoding local polynomial data and smoothness conditions through their stalks and restriction maps. By incorporating faces of all dimensions, this construction allows compatibility conditions to be imposed directly on faces of arbitrary codimension. The global sections of a spline sheaf recover the corresponding spline space.
	
	A central result of this paper establishes a correspondence between Billera's homological construction and the sheaf cohomology of spline sheaves in every degree. More precisely, when the cell complex admits a suitable dual cell decomposition, we identify Billera's complex, up to a reversal of degrees, with the cellular cochain complex of the corresponding spline sheaf. This identification provides a sheaf-cohomological interpretation of both the spline space and the lower homology groups of Billera's complex. An important advantage of the sheaf-theoretic formulation is that neither the construction of spline sheaves nor the computation of their cohomology requires the existence of a dual cell decomposition. In particular, spline sheaves can be constructed on more general cell complexes, including those whose underlying spaces are not manifolds. Moreover, we provide an algorithm for computing their cohomology directly from the underlying finite face poset and the restriction maps. For each fixed polynomial degree, this computation reduces to finite-dimensional linear algebra.
	
	The sheaf-theoretic framework also provides a common setting for studying how spline spaces change under local modifications of the underlying complex. We show that the results of DiPasquale \cite{dipasquale2024restriction} concerning enlarging a triangulation by attaching triangles can be understood in terms of sheaf cohomology with supports, relating the corresponding homological constructions to a standard cohomological operation. We further introduce refinement sheaves and use them to recover results of Schenck and Sorokina \cite{schenck2018subdivision} concerning spline spaces on refined complexes. These applications illustrate how restriction, extension, and refinement of spline spaces can be studied within a common sheaf-theoretic framework.
	
	Taken together, these results provide a unified sheaf-theoretic
	perspective on several fundamental problems in spline theory.
	A key feature of our approach is that the local-to-global structure
	of spline spaces is encoded directly in the face poset of the
	underlying cell complex. Within this framework, questions concerning
	local bases, restriction, extension, and refinement can be studied
	through general properties and constructions of sheaves, while
	classical homological methods acquire a natural interpretation in
	terms of sheaf cohomology. This perspective also suggests further
	applications of sheaf-theoretic techniques to spline theory,
	including the use of Mayer--Vietoris sequences to study spline spaces
	through decompositions of the underlying complex and the exploration
	of connections with finite element systems.
	
	The remainder of this paper is organized as follows. Section~2
	reviews the necessary background on sheaf theory, the Alexandrov
	topology, cellular sheaves, and classical homological methods in
	spline theory, including Billera's complex. Section~3 develops
	general results on sheaves over cell complexes equipped with the
	lower Alexandrov topology, with particular emphasis on the
	relationship between flasqueness and the existence of local bases.
	Section~4 introduces spline sheaves, establishes their connection
	with Billera's complex, and presents applications to the restriction,
	extension, and refinement of spline spaces. Finally, Section~5
	offers concluding remarks on connections with finite element
	systems, potential applications of the Mayer--Vietoris sequence,
	and the relationship between the present framework and related
	sheaf-theoretic approaches to generalized splines.
	
	\section*{Acknowledgment}
	The author thanks Ting Lin and Qingyu Wu for their contributions to the early discussions that helped shape this paper and identifying relevant 
	literature. The author is supported by the Beijing NSF BJNSF-1254042. 
	
	\section{Preliminaries}
	For the homological notions and techniques used in this paper, e.g. complexes, exactness, (co)homology, derived functors, etc., we refer the readers to \cite{weibel1994introduction}. We use bold face letters to denote complexes. For a chain complex 
	\begin{equation*}
		\bfC: \dots\to C_{i+1}\xrightarrow{\partial_{i+1}} C_{i}\xrightarrow{\partial_{i}} C_{i-1}\to\dots,
	\end{equation*}
	its $i$-th homology is 
	\begin{equation*}
		\HH_{i}(\bfC) =\frac{\ker\partial_{i}}{\im \partial_{i+1}}.
	\end{equation*}
	For a cochain complex
	\begin{equation*}
		\bfC: \dots\to C^{i-1}\xrightarrow{\delta^{i-1}} C^{i}\xrightarrow{\delta^{i}} C^{i+1}\to\dots,
	\end{equation*}
	its $i$-th cohomology is
	\begin{equation*}
		\HH^{i}(\bfC) =\frac{\ker\delta^{i}}{\im \delta^{i-1}}.
	\end{equation*}
	If $F$ is a \emph{left exact functor}, then its \emph{$i$-th right derived functor} (if exists) is denoted as $R^{i}F$. Similarly, if $F$ is a \emph{right exact functor}, then its \emph{$i$-th left derived functor} (if exists) is denoted $L_{i}F$.
	\subsection{Sheaves and sheaf cohomology}
	In this section, we briefly recall the standard definition of sheaves and sheaf cohomology, and some basic properties. For a detailed description of the sheaf theory, one may consult \cite{bredon2012sheaf}. 
	
	Let $X$ be a topological space. A \emph{presheaf} $\cF$ is a contravariant functor from the category of open sets of a topological space $X$ to the category of Abelian groups. In other words, $\cF$ assigns to each open subset $U\subseteq X$ an Abelian group $\cF(U)$, and it maps the inclusions $U\hookrightarrow V$, for each pair of open subsets $U,V$ to a \emph{restriction} $\rst_{V,U}:\cF(V)\to \cF(U)$. We refer to $\cF(U)$ as \emph{sections} of $\cF$ over $U$, and sometimes we use the notation $\Gamma(U,\cF)$. 
	\begin{Definition}
		Let $\cF$ be a presheaf over $X$. For $x\in X$, the \emph{stalk} of $\cF$ at $x$ is defined as
		\begin{equation*}
			\cF_{x} := \varinjlim_{x\in U}\cF(U),
		\end{equation*}
		where the direct limit is for all open subsets $U$ containing $x$, through the restriction maps $\rst$.
	\end{Definition}
	
	Let $\cF$ and $\cG$  be presheaves over $X$. A \emph{morphism} $\varphi: \cF\to\cG$ is a collection of morphisms $\{\varphi(U):\cF(U)\to\cG(U)\mid U ~\mbox{is an open subset of}~X\}$ that commute with the restriction maps, i.e., the diagram
	\begin{equation*}
		\begin{tikzcd}
			\cF(U) \arrow[r, "\varphi(U)"] \arrow[d, "\rho_{\cF}"] & \cG(U) \arrow[d, "\rho_{\cG}"] \\
			\cF(V) \arrow[r, "\varphi(V)"]                         & \cG(V)                        
		\end{tikzcd}
	\end{equation*}
	commutes. Note that a morphism $\varphi: \cF\to\cG$ of the presheaves induces a morphism $\varphi_{x}:\cF_{x}\to\cG_{x}$ on the stalks for any point $x\in X$.  
	\begin{Definition}
		A presheaf $\cF$ over $X$ is a \emph{sheaf} if the \emph{gluing axiom} holds, i.e. for any  open cover $\{U_{i}\}$ of any open subset $U$, the sequence
		\begin{equation*}
			0\to\cF(U)\to\prod_{i}\cF(U_{i})\to\prod_{i,j}\cF(U_{i}\cap U_{j})
		\end{equation*}
		is exact.
	\end{Definition}
	Because of the gluing axiom, the sheaf has a local nature, which can be illustrated by the following lemma:
	\begin{Lemma}
		Let $\varphi: \cF\to\cG$ be a morphism of sheaves on $X$. Then $\varphi$ is an isomorphism if and only if the induced map on the stalk $\varphi_{x}:\cF_{x}\to\cG_{x}$ is an isomorphism for every $x\in X$.
	\end{Lemma}
	\begin{proof}
		See \cite[Proposition II.1.1]{hartshorne2013algebraic}.
	\end{proof}
	
	The \emph{$i$-th sheaf cohomology} is defined as 
	\begin{equation*}
		\HH^{i}(X;\cF) = R^{i}\Gamma(X;\cF).
	\end{equation*}
	Hence,
	\begin{equation*}
		\HH^{0}(X;\cF) \simeq \Gamma(X;\cF).
	\end{equation*}
	For $i> 0$, $\HH^{i}(X;\cF)$ measures the ``obstruction" for local solutions to glue into global ones. 
	\begin{Definition}
		A sheaf $\cF$ over a topological space $X$ is \emph{flasque} if for any pair of open sets $U\subseteq V$, the restriction map $\rst^{V}_{U}:\cF(V)\to\cF(U)$ is surjective. 
	\end{Definition}
	In particular, since for flasque sheaves local solution can always extent to global ones, there is no obstructions.
	\begin{Lemma}\label{lemma:flasque_sheaf_cohom_vanishes}
		If $\cF$ is a flasque sheaf over $X$, then
		\begin{equation*}
			\HH^{i}(X;\cF)=0~\mbox{for}~i>0.
		\end{equation*}
	\end{Lemma}
	\begin{proof}
		See \cite[Proposition III.2.5]{hartshorne2013algebraic}.
	\end{proof}
	
	\begin{Definition}
		For a topological space $X$, the \emph{dimension} of $X$ is the supremum of all integers $n$ such that there exists a chain 
		\begin{equation*}
			Z_{0}\subset Z_{1}\subset \dots \subset Z_{n}
		\end{equation*}
		of distinct irreducible closed subsets of $X$. A topological space $X$ is called \emph{Noetherian} if it satisfies the descending chain condition for closed subsets: for any sequence $Y_{1}\supset Y_{2}\supset\dots$ of closed subsets, there is an integer $r$ such that $Y_{r}=Y_{r+1}=\dots$.
	\end{Definition}
	
	\begin{Lemma}[A Vanishing Theorem of Grothendieck]\label{lemma:Grothendieck_vanishing_Thm}
		Let $X$ be a Noetherian topological space of dimension $n$. Then for all $i>n$ and all sheaves of abelian groups $\cF$ on $X$, we have $\HH^{i}(X,\cF)=0$.
	\end{Lemma}
	\begin{proof}
		See \cite[Theorem III.2.7]{hartshorne2013algebraic}.
	\end{proof}
	
	\subsubsection{\v{C}ech cohomology}
	Let $\frakU=\{U_{i}\mid i\in I\}$ be an open covering of a space $X$ indexed by a set $I$. Assume $\cF$ is a presheaf on $X$. The \Cech~cochains are defined as
	\begin{equation*}
		\check{C}^{p}(\frakU;\cF) := \prod_{J\subset I,~|J|=p+1}\cF(\cap_{i\in J}U_{i}),
	\end{equation*}
	and the differential $\delta^{p}:\check{C}^{p}(\frakU,\cF)\to \check{C}^{p+1}(\frakU,\cF)$ is defined by 
	\begin{equation*}\label{cohomology-equation-d-cech} 
		\delta^{p}(\sff)_{i_0\ldots i_{p + 1}} = \sum_{j = 0}^{p + 1} (-1)^ j \sff_{i_0\ldots \hat i_ j \ldots i_{p + 1}}|_{U_{i_0\ldots i_{p + 1}}},
	\end{equation*}
	where $U_{i_{0},\dots,i_{p}}= U_{i_{0}}\cap\dots\cap U_{i_{p}}$. One may check that $\delta^{p}\circ\delta^{p-1}=0$, and hence $(\check{C}^{\bullet},\delta)$ is a cochain complex. Its cohomology is called the \emph{\Cech~ cohomology}.
	
	We say an open cover $\frakU=\{U_{i}\}$ of $X$ is a \emph{Leray cover} with respect to a sheaf $\cF$ over $X$, if for every nonempty finite set $\{i_{1},\dots,i_{m}\}$ of indices, and for all $p>0$,  $\HH^{p}(U_{i_{1}}\cap\dots\cap U_{i_{m}};\cF)=0$.
	\begin{Lemma}[Leray acyclic-cover theorem]\label{lemma:Leray_thm}
		Let $\cF$ be a sheaf over $X$ and $\frakU$ be an open cover of $X$. We have
		\begin{equation*}
			\cF(X) \simeq \CechHH^{0}(\frakU;\cF).
		\end{equation*}
		If in addition $\frakU$ is a Leray cover of $X$ with respect to $\cF$, then
		\begin{equation*}
			\CechHH^{p}(\frakU;\cF) \simeq \HH^{p}(X;\cF),~\mbox{for all}~p\geq 0.
		\end{equation*}
	\end{Lemma}
	\begin{proof}
		See \cite[page 209]{godement1973topologie}.
	\end{proof}
	
	\begin{Lemma}[Mayer-Vietories]\label{lemma:mayer-vietories}
		Let $X$ be a topological space, let $\cF$ be a sheaf of
		abelian groups on $X$, and let $U,V\subseteq X$ be open subsets such
		that $X=U\cup V$. Then there is a long exact sequence
		\[
		\begin{aligned}
			0 \longrightarrow {}&
			H^0(X,\mathcal{F})
			\longrightarrow
			H^0(U,\mathcal{F})\oplus H^0(V,\mathcal{F})
			\longrightarrow
			H^0(U\cap V,\mathcal{F}) \\
			\longrightarrow {}&
			H^1(X,\mathcal{F})
			\longrightarrow
			H^1(U,\mathcal{F})\oplus H^1(V,\mathcal{F})
			\longrightarrow
			H^1(U\cap V,\mathcal{F})
			\longrightarrow \cdots .
		\end{aligned}
		\]
		Equivalently, for every $i\geq 0$, the sequence contains the exact
		segment
		\[
		H^i(X,\mathcal{F})
		\longrightarrow
		H^i(U,\mathcal{F})\oplus H^i(V,\mathcal{F})
		\longrightarrow
		H^i(U\cap V,\mathcal{F})
		\longrightarrow
		H^{i+1}(X,\mathcal{F}).
		\]
		The middle map is the difference of the restriction maps.
	\end{Lemma}
	\begin{proof}
		See \cite[Tag 01E9]{stacks-project}.
	\end{proof}
	
	\subsubsection{Sheaf cohomology with supports}
	\begin{Definition}
		Let $X$ be a topological space, let $Z \subseteq X$ be a closed
		subset, and let $\cF$ be a sheaf of abelian groups on $X$.
		The group of \emph{global sections of $\cF$ with support in $Z$} is
		defined by
		\[
		\Gamma_Z(X,\cF)
		:=
		\left\{
		\sff \in \Gamma(X,\cF)
		\,\middle|\,
		\supp(\sff) \subseteq Z
		\right\}.
		\]
		The functor
		\[
		\Gamma_Z(X,-)
		\]
		is left exact. Its right derived functors are denoted by
		\[
		\HH_Z^i(X,\cF)
		:=
		R^i\Gamma_Z(X,\mathcal{F}),
		\]
		and are called the \emph{cohomology groups of $\mathcal{F}$ with
			support in $Z$}.
	\end{Definition}
	\begin{Definition}
		If $U\subseteq X$ is an open subset and $\cF$ is a sheaf over $X$, we define the \emph{restriction} of $\cF$ to $U$, by
		\begin{equation*}
			\cF|_{U}(V) :=\cF(V),~\mbox{for each open subset}~V\subseteq U.
		\end{equation*}
	\end{Definition}
	\begin{Lemma}\label{lemma:cohomology_with_support}
		Let $Z \subseteq X$ be a closed subset, and set
		\[
		U := X \setminus Z.
		\]
		Then there is a long exact sequence
		\[
		\cdots
		\rightarrow H_Z^i(X,\cF)
		\rightarrow H^i(X,\cF)
		\rightarrow H^i(U,\cF|_U)
		\rightarrow H_Z^{i+1}(X,\cF)
		\rightarrow H^{i+1}(X,\cF)
		\rightarrow \cdots .
		\]
	\end{Lemma}
	\begin{proof}
		See \cite[Lemma 20.34.5, Tag 0G6Y]{stacks-project}.
	\end{proof}
	\begin{Corollary}\label{cor:cohom_support_cone}
		If $\bfE$ and $\bfF$ are cochain complexes such that $\HH^{i}(\bfE)=\HH^{i}(U;\cF|_{U})$, $\HH^{i}(\bfF)=\HH^{i}(X;\cF)$ for all $i$ and the map $\varphi:\bfF\to\bfE$ induces the restriction $\Gamma(X;\cF)\to \Gamma(U;\cF|_{U})$, then
		\begin{equation*}
			\HH^{i}_{Z}(X;\cF) = \HH^{i}(\cone(\varphi)[-1]),
		\end{equation*}
		where $\cone(\varphi)$ is the mapping cone of $\varphi$.
	\end{Corollary}

	\subsection{Sheaves over posets}
	Let $(X,\leq)$ be a poset. One can make it a topological space, called an \emph{Alexandrov space}, by endowing it with the \emph{Alexandrov topology}.
	\begin{Definition}
		The \emph{lower Alexandrov topology} on a poset $(X,\leq)$ is the topology whose open sets are the sets that satisfy the following property:
		\begin{equation*}
			x\in U ~\mbox{and}~x\geq y~\implies~y\in U 
		\end{equation*}
		A basis is given by $U_{x}:=\{y\in X\mid x\geq y\}$, the \emph{open star at $x$}, for all $x\in X$. The \emph{closure of $x$} is defined as $C_{x}:=\{y\in X\mid y\geq x\}$. We call an open set $U\subseteq X$ \emph{principal} if $U=U_{x}$ for some $x\in X$. 
		We call a finite Alexandrov space \emph{principal} if $X = U_{x}$ for some $x\in X$, where $x$ is called the \emph{generator} of $U_{x}$.
		
		Every lower Alexandrov space has a dual topology defined by reversing the order. We call it the \emph{upper Alexandrov topology}.
		
		If $X$ is an Alexandrov space, we denote by $X^{\vee}$ the same poset with the dual topology.
	\end{Definition}
	
	Throughout the paper, all Alexandrov spaces are assumed to be $T_{0}$. 
	
	\begin{Remark}
		Note that for every $x\in X$, the \emph{punctured open star} 
		\begin{equation*}
			\Hat{U}_{x}:=U_{x}\setminus\{x\}
		\end{equation*}
		is also open.
	\end{Remark}
	
	
	\begin{Lemma}\label{lemma:stalk_posets}
		Let $X$ be an Alexandrov space. Assume that $\cF$ is a sheaf over $X$. Then $\cF_{x}=\cF(U_{x})$ for each $x\in U$.
	\end{Lemma}
	\begin{proof}
		This is because $U_{x}=\varprojlim_{x\in U}U$ and $\cF$ is a contravariant funtor.
	\end{proof}
	\begin{Lemma}\label{lemma:abelian_data}
		Let $X$ be an Alexandrov space. An \emph{abelian data} $\sfF$ on $X$ is the following data:
		\begin{itemize}
			\item For $x\in X$, it assigns an abelian group $\sfF(x)$;
			\item For each pair $x\leq y$ in $X$, a group homomorphism $\phi_{x,y}:\sfF(x)\to\sfF(y)$, such that 
			\begin{equation*}
				\phi_{x,x}=\identity~\mbox{for any}~x,~\mbox{and}~\phi_{y,z}\circ\phi_{x,y}=\phi_{x,z}~\mbox{for each triple}~x\leq y\leq z~\mbox{in}~X.
			\end{equation*}
		\end{itemize}
		Then every abelian data defines a sheaf $\cF$ on $X$ by
		\begin{align*}
			\cF_{x}:= \sfF(x),~\mbox{for each}~x\in X,~\mbox{and}~\rst_{U_{x},U_{y}}:= \phi_{x,y}.
		\end{align*}
		Conversely, every sheaf defines an abelian data $\sfF$.
	\end{Lemma}
	\begin{proof}
		See \cite[Theorem 1.8]{sanchez2020homology}.
	\end{proof}
	
	\subsubsection{A criterion for flasqueness}
	\begin{Lemma}\label{lemma:flasqueness_is_local}
		Let $X$ be a finite Alexandrov space with the lower Alexandrov topology. Assume $\cF$ is a sheaf over $X$. The following conditions are equivalent:
		\begin{enumerate}
			\item $\cF$ is flasque.
			\item $\cF|_{U_{\alpha}}$ is flasque for each $\alpha\in X$.
			\item $\cF|_{U_{\sigma}}$ is flasque for each maximal element $\sigma$ of $X$.
		\end{enumerate}
	\end{Lemma}
	\begin{proof}
		It is clear that (1) $\implies$ (2) $\implies$ (3). We only need to show that (3) $\implies$ (1).
		
		Assume $U\subseteq V$ is a pair of open subsets of $X$. Since $X$ is finite, we can always cover $V$ by $U$ together with a finite number of open stars $U_{\sigma}$ such that $\sigma$'s are maximal in $X$. Hence, we may assume that $V=U\cup U_{\sigma}$. By (3), $\cF|_{U_{\sigma}}$ is flasque. Therefore, $\cF(U_{\sigma})\to\cF(U\cap U_{\sigma})$ is surjective.
		
		This implies that for any $\sff\in\cF(U)$, there exists a $\sfg\in\cF(U_{\sigma})$ such that $\rst_{U_{\sigma},U\cap U_{\sigma}}(\sfg)=\rst_{U,U\cap U_{\sigma}}(\sff)$. Since $\cF$ is a sheaf, there is an $\sfh\in\cF(V)$ such that $\rst_{V,U}(\sfh)=\sff$.
	\end{proof}
	
	\begin{Lemma}\label{lemma:flasque_on_principal}
		Assume $K$ is a principal Alexandrov space with the generator $0_{K}$. Let $\cF$ be a sheaf over $K$. Then $\cF$ is flasque if and only if $\cF(U_{x})\to \cF(\Hat{U}_{x})$ is surjective for every $x\in K$.
	\end{Lemma}
	\begin{proof}
		Since the ``only if" part is trivial, we only prove the ``if" part.
		
		First, we observe that $\cF$ is flasque if $\rst_{K,U}\cF(K)\to \cF(U)$ is surjective for each open subset $U\subseteq K$. Indeed, if for any $\sff\in \cF(U)$, there is a preimage $\sff'\in\cF(K)$, then for any open subset $V$ that contains $U$, $\rst_{K,V}(\sff')\in\cF(V)$ is a preimage of $\sff$.
		
		Next, we prove the lemma by induction on $n=\dim K$. If $n=0$, then $K=\{0_{K}\}$ and $\cF$ is flasque. Assume the lemma holds for all $i$-dimensional principal Alexandrov spaces for $i<n$. Note that for each $x\in \Hat{U}_{0_{K}}$, $\dim U_{x}\leq n-1$, therefore, $\cF|_{U_{x}}$ is flasque by the induction hypothesis. Thus, it follows by \Cref{lemma:flasqueness_is_local} that $\cF|_{\Hat{U}_{0_{K}}}$ is flasque. We only need to prove that $\cF$ is flasque if $\cF|_{\Hat{U}_{0_{K}}}$ is flasque and $\rst_{K,U_{0_{K}}}:\cF(K)\to \cF(\Hat{U}_{0_{K}})$ is surjective. This is true, because for each proper open subset $U$ of $K$, the restriction map factors through $\rst_{K,\Hat{U}_{0_{K}}}$. As a result, these two conditions imply that $\rst_{K,U}$ is surjective for each open subset $U\subseteq K$. This completes the proof.
	\end{proof}
	
	Putting together \Cref{lemma:flasqueness_is_local} and \Cref{lemma:flasque_on_principal}, we have the following corollary, which allows checking the flasqueness of a finite Alexandrov space effectively.
	
	\begin{Corollary}\label{lemma:effective_flasqueness_check}
		Let $X$ be a finite Alexandrov space and let $\cF$ be a sheaf over $X$. Then $\cF$ is flasque if and only if $\rst_{U_{x},\Hat{U}_{x}}$ is surjective for each $x\in X$.
	\end{Corollary}
	
	\subsection{Cellular sheaves and cellular sheaf cohomology}\label{subsection:cellular_sheaf}
	In this section, we recall the definitions and properties of cellular sheaves from \cite{curry2014sheaves}. 
	\begin{Definition}
		A \emph{regular cell complex} is a pair $(|\Delta|,\Delta)$, where $|\Delta|$ is a topological space equipped with a partition into pieces $\{\alpha\mid \alpha\in \Delta\}$ called \emph{cells}, satisfying the following properties:
		\begin{itemize}
			\item Locally finite: Each point $p\in |\Delta|$ has an open neighborhood intersection only finitely many $\alpha$.
			\item Every $\alpha\in \Delta$ is homeomorphic to $\RR^{i}$ for some $i$. In this case, we call $\alpha$ an \emph{$i$-cell}. There is a homeomorphism from the closed ball $B^{i}$ to $\bar{\alpha}$ that sends the interior of the ball to $\alpha$. The set of all $i$-cells is denoted by $\Delta_{i}$. 
			\item Axiom of the Frontier: If $\bar{\beta}\cap \alpha$ is non-empty, then $\alpha\subset \beta$. In this case, we say that $\alpha$ is a \emph{face} of $\beta$.
		\end{itemize}
	\end{Definition}
	
	\begin{Definition}
		A \emph{cell complex} is a pair $(|\Delta|,\Delta)$ whose one point compactification is a regular cell complex. 
	\end{Definition}
	
	\begin{Definition}
		We call $\Delta$ the \emph{index set} of the cell complex $(|\Delta|,\Delta)$. The \emph{face relation} yields a natural order on $\Delta$, i.e. $\sigma\leq \tau$ if $\sigma$ is a face of $\tau$. 
	\end{Definition}
	From now on, we will always consider $\Delta$ as a poset whose order is given by the face relation. 
	
	\begin{Definition}
		Let $(|\Delta|,\Delta)$ be a cell complex. A \emph{cellular sheaf} $\cF$ valued in abelian groups on $\Delta$ contains the following data:
		\begin{itemize}
			\item For each cell $\alpha\in \Delta$, it assigns an abelian group $\cF_{\alpha}$;
			\item For each pair $\alpha\leq \beta$ in $\Delta$, a \emph{restriction map} $\rst_{\alpha,\beta}:\cF_{\alpha}\to\cF_{\alpha}$, such that 
			\begin{equation*}
				\rst_{\beta,\eta}\circ\rst_{\alpha,\beta}=\rst_{\alpha,\eta}~\mbox{for each triple}~\alpha\leq \beta\leq \eta~\mbox{in}~\Delta.
			\end{equation*}
		\end{itemize}
	\end{Definition}
	
	\begin{Definition}
		Given a cellular sheaf $\cF$ on $\Delta$, its \emph{compactly supported cochains} in degree $i$ is defined to be
		\begin{equation*}
			C^{i}_{c}(\Delta;\cF) =\bigoplus_{\alpha\in \Delta_{i}}\cF_{\alpha}.
		\end{equation*}
		These vector spaces are graded components in a complex of vector spaces $\bfC^{\bullet}_{c}(X;\cF)$. The differentials are defined by
		\begin{equation*}
			\delta^{i}_{c}=\sum_{\alpha\leq \beta,\alpha\in X_{i},\beta\in X_{i+1}}[\alpha:\beta]\rho_{\beta,\alpha},
		\end{equation*}
		where $[\alpha:\beta]$ is a \emph{signed incidence relation} that makes $\delta^{i+1}_{c}\circ\delta^{i}_{c}=0$. See \cite[Definition 4.14]{curry2018dualities} for details. The cohomology of the complex $\bfC^{\bullet}_{c}(X;\cF)$ is defined to be the \emph{compactly supported cohomology} of $\cF$, written $\bar{\HH}^{i}_{c}(X;\cF)$.
	\end{Definition}
	\begin{Definition}
		Let $X$ be a cell complex and $\cF$ be a cellular sheaf on $X$. Let $j:X'\to X$ be the subcomplex consisting of cells that do not have vertices in the one-point compactification of $X$. Define the \emph{ordinary cochains} and \emph{cohomology} by
		\begin{equation*}
			\bfC^{\bullet}(X;\cF) :=\bfC^{\bullet}_{c}(X';j^{*}\cF),~\bar{\HH}^{i}(X;\cF) :=\bar{\HH}^{i}_{c}(X';j^{*}\cF).
		\end{equation*}
	\end{Definition}
	
	\begin{Lemma}\label{lemma:poset_sheaf_cellular}
		Let $(|\Delta|,\Delta)$ be a cell complex. A cellular sheaf on $\Delta$ is a sheaf on $\Delta$ equipped with the upper Alexandrov topology. 
	\end{Lemma}
	\begin{proof}
		This is an immediate consequence of \Cref{lemma:abelian_data}. Also see Corollary 4.2.13 in \cite{curry2014sheaves}.
	\end{proof}
	
	The following lemma shows that the definition of cellular sheaf cohomology agrees with the standard definition using injective resolutions.
	
	\begin{Lemma}[Shepard]\label{lemma:ShepardCurry}
		Let $(|\Delta|,\Delta)$ be a cell complex and $\cF$ be a cellular sheaf on $\Delta$. Then
		\begin{equation*}
			\Gamma(\Delta;\cF) \simeq \bar{\HH}^{0}(\Delta;\cF),
		\end{equation*}
		and
		\begin{equation*}
			R^{i}\Gamma(\Delta;\cF) \simeq \bar{\HH}^{i}(\Delta;\cF).
		\end{equation*}
	\end{Lemma}
	\begin{proof}
		Shepard outlines a proof in \cite{shepard1985cellular}. 
	\end{proof}

	\subsection{Homological algebra methods on splines}
	In this section, $\Delta\subset\RR^{n}$ is a finite pure $n$-dimensional polyhedral complex. We denote by $\Delta^{\circ}$ the interior of $\Delta$ throughout the paper. For a given $\Delta$ and integers $r,k\geq 0$, the \emph{spline space} $\SSp^{r}_{k}(\Delta)$ is defined as
	\begin{equation*}
		\SSp^{r}_{k}(\Delta)=\{f\in C^{r}(\Delta)\mid f|_{\sigma}\in\sfR_{\leq k}~\mbox{for each}~n\mbox{-face}~\sigma\},
	\end{equation*}
	where $\sfR=\RR[x_{1},\dots,x_{n}]$ is the ring of polynomial functions over $\RR^{n}$, and $\sfR_{\leq k}$ denote the set of polynomials in $\sfR$ with degree not more than $k$.
	\begin{Definition}[Spline spaces with mixed smoothness]
		Suppose $\Delta\subseteq\RR^{n}$ is a simplicial complex. Given an integer $r_{\alpha}$ for each $\alpha\in \Delta$ and an integer $k\geq 0$. Denote ${\bm r} =\{ r_{\alpha}\mid \alpha\in \Delta\}$. The space $\SSp^{\bm r}_{k}(\Delta)$ of splines with \emph{mixed smoothness} on $\Delta$ is defined as the set of all $C^{0}$-continuous functions on $\Delta$ which are splines with smoothness $r_{\alpha}$ across the face $\alpha$ for each $\alpha\in\Delta^{\circ}$.
	\end{Definition}
	Note that if $r_{\alpha}=r$ for the same $r\geq 0$ and for each $\alpha\in\Delta$, we will write $\SSp^{r}_{k}(\Delta)$ for $\SSp^{\bm r}_{k}(\Delta)$. We denote
	\begin{equation*}
		\SSp^{r}(\Delta) = \bigcup_{k\geq 0}\SSp^{r}_{k}(\Delta)~\mbox{and}~\SSp^{\bm r}(\Delta) = \bigcup_{k\geq 0}\SSp^{\bm r}_{k}(\Delta).
	\end{equation*}
	\begin{Definition}[Superspline spaces]
		Suppose $\Delta\subseteq\RR^{n}$ is a simplicial complex. Given an integer $k\geq 0$, and an $n$-tuple of integers ${\bm r} = (r_{1},\dots,r_{n})$ such that $0\leq r_{1}\leq r_{2}\leq \dots\leq r_{n}$, called the \emph{smoothness vector}, the \emph{superspline space} is defined as the spline space with mixed smoothness such that $r_{\alpha}=r_{s}$ if $\codim \alpha =s$. 
	\end{Definition}
	
	Consider the embedding $\RR^{n}\to \RR^{n+1}$ by identifying $\RR^{n}$ with the hyperplane $\{x_{0}=1\}\subseteq \RR^{n+1}$. Let $\Hat{\Delta}$ be the \emph{cone} over $\Delta$, that is, the join of $\Delta$ with the origin in $\RR^{n+1}$. 
	\begin{Lemma}[{\cite[Proposition 3.5]{toshniwal2023algebraic}}]
		Assume that $\Delta$ is a pure and hereditary simplicial complex. The space $\SSp^{\bm r}(\Hat{\Delta})$ is a graded $\RR$-algebra and
		\begin{equation*}
			\SSp^{\bm r}_{k}(\Delta)\simeq \SSp^{\bm r}(\Hat{\Delta})_{k}~\mbox{for all}~k\geq 0,
		\end{equation*}
		as $\RR$-vector spaces, where $\SSp^{\bm r}(\Hat{\Delta})_{k}$ is the degree $k$ component of $\SSp^{\bm r}(\Hat{\Delta})$.
	\end{Lemma}
	
	Billera introduced the use of homological algebra in spline theory in \cite{billera1988homology}. We generalize his construction to work on spline spaces with mixed smoothness as follows.
	
	Let $\sfS=\RR[x_{0},x_{1},\dots,x_{n}]$. For each face $\alpha\in \Delta$, we denote its cone in $\Hat{\Delta}$ by $\Hat{\alpha}$. Define
	\begin{equation}\label{eq:def_I}
		\idealI(\alpha):=\{f\in\sfS\colon f~\mbox{vanishes on}~\Hat{\alpha}\}.
	\end{equation}
	One may verify that $\idealI(\alpha)$ is a homogeneous ideal of $\sfS$. We also define
	\begin{equation}\label{eq:def_Ir}
		\idealI(\alpha;\bm r)=\idealI(\alpha)^{r_{\alpha}+1},
	\end{equation}
	and
	\begin{equation}\label{eq:def_J}
		\idealJ(\alpha;\bm r)=\bigcap_{\beta\subseteq \alpha}\idealI(\beta;\bm r).
	\end{equation}
	
	Let $(\bfS,\partial_{\bullet})$ be the relative simplicial complex $\bfC(\Delta,\partial \Delta)$ with coefficients in $\sfS$. The \emph{Billera's complex} $\bfB^{\bm r}(\Delta)$ is a quotient complex of $\bfS$ defined as
	\begin{equation*}
		\bfB^{\bm r}(\Delta) : 0\to \bigoplus_{\sigma\in \Delta_{n}} \sfS\xrightarrow{\partial}\bigoplus_{\tau\in \Delta^{\circ}_{n-1}}\sfS/\idealJ(\tau;\bm r)\xrightarrow{\partial}\dots\xrightarrow{\partial}\bigoplus_{\gamma\in\Delta_{0}^{\circ}}\sfS/\idealJ(\gamma;\bm r)\to 0.
	\end{equation*}
	The \emph{Billera-Schenck-Stillman(BSS) complex} is a modification of Billera's construction made by Schenck and Stillman in \cite{schenck1997family} and \cite{schenck1997local}. In \cite{toshniwal2023algebraic}, Toshniwal and Villamizar defined the BSS complex for splines with mixed smoothness: Let 
	\begin{equation}\label{eq:BSS_ideals}
		\begin{split}
			\Tilde{\idealJ}(\tau;\bm r) = \bigcap_{\beta\subseteq\tau}\idealI(\beta;\bm r),~\mbox{for}~\tau\in\Delta^{\circ}_{n-1},\\
			\Tilde{\idealJ}(\alpha;\bm r) = \sum_{\alpha\subseteq\tau,\tau\in\Delta^{\circ}_{n-1}}\idealJ(\tau;\bm r),~\mbox{for}~\alpha\in\Delta^{\circ}_{\leq n-2}.
		\end{split}
	\end{equation}
	The BSS complex is defined as
	\begin{equation*}
		\BSS^{\bm r}(\Delta):0\to \bigoplus_{\sigma\in \Delta_{n}} \sfS\xrightarrow{\partial}\bigoplus_{\tau\in \Delta^{\circ}_{n-1}}\sfS/\Tilde{\idealJ}(\tau;\bm r)\xrightarrow{\partial}\dots\xrightarrow{\partial}\bigoplus_{\gamma\in\Delta_{0}^{\circ}}\sfS/\Tilde{\idealJ}(\gamma;\bm r)\to 0.
	\end{equation*}
	
	\begin{Lemma}
		Let $\Delta$ be a pure and heredity simplicial complex and $X$ be its index set. Then
		\begin{equation*}
			\SSp^{\bm r}(\Hat{\Delta})\simeq\HH_{n}(\BSS^{\bm r}(\Delta)) = \HH_{n}(\bfB^{\bm r}(\Delta)).
		\end{equation*}
	\end{Lemma}
	\begin{proof}
		The first isomorphism is proved by \cite[Theorem 3.3 and Corollary 3.4]{toshniwal2023algebraic}. The second equality is because the first two terms of $\BSS^{\bm r}(\Delta)$ and $\bfB^{\bm r}(\Delta)$ are identical.
	\end{proof}
	
	\section{Sheaves over cell complexes with the lower Alexandrov topology}
	\label{sec:spline_sheaves}
	Throughout this section, we assume that $\Delta$ is a (finite) cell complex and let $X(\Delta)$ be its index set equipped with the lower Alexandrov topology. That is, 
	\begin{equation*}
		X(\Delta) = \{\alpha\mid \alpha~\mbox{is a face in}~\Delta\},
	\end{equation*}
	and $U\subseteq X(\Delta)$ is an open subset of $X(\Delta)$ if and only if faces in $U$ form a subcomplex of $\Delta$. We denote $X(\Delta)^{i}=\Delta_{i}$, the set of $i$-faces in $\Delta$.
	
	To avoid confusion, for $\alpha\in\Delta$, we use the notation $\st_{\Delta}(\alpha)$ for the open star of $\alpha$ in $\Delta$, and $\bar{\alpha}$ for the closure of $\alpha$ in $\Delta$. In particular, $\st_{\Delta}(\alpha)=C_{\alpha}$ and $\bar{\alpha}=U_{\alpha}$ as subsets of $X(\Delta)$. The notation $\partial\alpha$ always means the boundary of $\bar{\alpha}$ in $\Delta$.
	
	By \Cref{lemma:stalk_posets} and \Cref{lemma:abelian_data}, explicitly, a sheaf $\cF$ over $X(\Delta)$ is given by the following Abelian data:
	\begin{itemize}
		\item An abelian group $\cF_{\alpha}$ for each $\alpha\in\Delta$;
		\item Restriction maps $\rst_{\alpha,\beta}:\cF_{\alpha}\to\cF_{\beta}$ for each pair $\beta\subseteq\alpha$ such that $\rst_{\eta,\beta}\circ\rst_{\alpha,\beta}=\rst_{\alpha,\eta}$ for any triple $\eta\subseteq \beta\subseteq\alpha$, and $\rst_{\alpha,\alpha}=\identity$.
	\end{itemize}
	
	Note that the classical theory of cellular sheaves as in \Cref{subsection:cellular_sheaf} does not always apply to sheaves over $X(\Delta)$, because cellular sheaves are sheaves over a cell complex with the upper Alexandrov topology. We introduce the notion of combinatorially dualizable, so that we can consider sheaves over $X(\Delta)$ as cellular sheaves in some cases.
	
	\begin{Definition}
		A cell complex $\Delta$ is called \emph{combinatorially dualizable} if the opposite of its face poset is isomorphic to the face poset of a cell complex.
	\end{Definition}
	
	\begin{Example}
		When $|\Delta|$ is a compact $n$-manifold, $\Delta$ has a dual cell structure $\Delta^{\vee}$. Therefore, $\Delta$ is combinatorially dualizable. In fact,
		\begin{equation*}
			X(\Delta) = X(\Delta^{\vee})^{\vee}.
		\end{equation*}
		In this case, we denote $X(\Delta)_{i}=\Delta^{\vee}_{i}$, the set of $i$-cells of $\Delta^{\vee}$, and hence $X(\Delta)_{i}=X(\Delta)^{n-i}$.
	\end{Example}
	
	\begin{Lemma}\label{lemma:ordinary_cochains_Delta}
		Let $\Delta$ be a cell complex and let $\cF$ be a sheaf over $X = X(\Delta)$. If $\Delta$ is combinatorially dualizable, then $\cF$ can be realized as a cellular sheaf over $X^{\vee}$, and the sheaf cohomology is the the ordinary cohomology, i.e.
		\begin{equation*}
			\HH^{i}(X;\cF) = \bar{\HH}^{i}(X^{\vee};\cF).
		\end{equation*}
		In particular, if $|\Delta|$ is a closed $n$-manifold, then the ordinary cochain complex $\bfC^{\bullet}(X;\cF)$ of $\cF$ is of the form
		\begin{equation}\label{eq:ordinary_cochains_Delta}
			0\to \bigoplus_{\sigma\in\Delta_{n}}\cF_{\sigma}\xrightarrow{\delta^{0}}\bigoplus_{\tau\in\Delta^{\circ}_{n-1}}\cF_{\tau}\xrightarrow{\delta^{1}}\dots\xrightarrow{\delta^{n-1}}\bigoplus_{\gamma\in\Delta^{\circ}_{0}}\cF_{\gamma}\to 0.
		\end{equation}
	\end{Lemma}
	\begin{proof}
		The first statement follows by \Cref{lemma:poset_sheaf_cellular} and \Cref{lemma:ShepardCurry}.
		
		For the second statement, let $\Delta^{\vee}$ be the dual cell complex of $\Delta$. For each $\alpha\in\Delta$, denote by $\alpha^{\vee}$ the corresponding cell of $\alpha$ in $\Delta^{\vee}$. Since $X(\Delta)$ is the index set of $\Delta^{\vee}$ with the upper Alexandrov topology, the ordinary cochain complex is of the form
		\begin{equation*}
			0\to \bigoplus_{\sigma^{\vee}\in X'_{0}}\cF_{\sigma}\xrightarrow{\delta^{0}}\bigoplus_{\tau^{\vee}\in X'_{1}}\cF_{\tau}\xrightarrow{\delta^{1}}\dots\xrightarrow{\delta^{n-1}}\bigoplus_{\gamma\in X'_{n}}\cF_{\gamma}\to 0,
		\end{equation*}
		where $X'$ is the subcomplex of $X(\Delta)$ consisting of cells that do not have vertices in the one-point compactification of $\Delta^{\vee}$. Note that $\alpha^{\vee}\in X'$ if and only if $\alpha\in \Delta -\partial \Delta$. Thus, the ordinary cochains of $\cF$ are of the form \eqref{eq:ordinary_cochains_Delta}.
	\end{proof}
	
	\begin{Example}
		Assume $|\Delta|$ is a closed $n$-manifold. Let $\sfA$ be an abelian group. Define the \emph{constant sheaf} $\underline{\sfA}$ over $X=X(\Delta)$ by
		\begin{equation*}
			\underline{\sfA}_{\alpha}:= \sfA,~\mbox{for each}~\alpha\in\Delta.
		\end{equation*}
		Then $\HH^{i}(X;\underline{\sfA})=\HH_{i}(\Delta,\partial\Delta;\sfA)$, where $\HH_{i}(\Delta,\partial\Delta;\sfA)$ is the relative homology with the coefficients in $\sfA$.
	\end{Example}
	
	Specializing \Cref{lemma:mayer-vietories} to $X=X(\Delta)$, we have
	\begin{Corollary}[Mayer-Vietoris]\label{cor:mv_lower_alexandrov}
		Let $\Delta$ be a cell complex and let $X=X(\Delta)$. Assume $\Delta'$ and $\Delta''$ are subcomplexes of $\Delta$ such that $\Delta =\Delta'\cup\Delta''$. Let $\cF$ be a sheaf over $X$, and let $U= X(\Delta')$, $V=X(\Delta'')$ and $Y=X(\Delta'\cap\Delta'')$.  Then there is a long exact sequence
		\begin{equation}
			\begin{aligned}
				0 \longrightarrow {}&\HH^0(X;\mathcal{F})
				\longrightarrow
				\HH^0(U;\mathcal{F})\oplus \HH^0(V;\mathcal{F})
				\longrightarrow
				\HH^0(Y;\mathcal{F}) \\
				\longrightarrow {}&
				\HH^1(X;\mathcal{F})
				\longrightarrow
				\HH^1(U;\mathcal{F})\oplus \HH^1(V;\mathcal{F})
				\longrightarrow
				\HH^1(Y;\mathcal{F})
				\longrightarrow \cdots .
			\end{aligned}
		\end{equation}
	\end{Corollary}
	\begin{proof}
		The only thing to prove is $X(\Delta'\cap \Delta'')=X(\Delta')\cap X(\Delta'')$, and it is clear from the definition. 
	\end{proof}
	
	\subsection{Computing sheaf cohomology}\label{subsection:computing_cohomology}
	In this subsection, we summarize the computation methods for sheaf cohomology over $X=X(\Delta)$. We divide them into three cases, from the underlying space with the nicest property to the most general case:
	\begin{itemize}
		\item If $\Delta$ is combinatorially dualizable, then the ordinary cochain complex gives the most effective way of computing the sheaf cohomology. See \Cref{lemma:ordinary_cochains_Delta}.
		\item If $\Delta$ is a polyhedral complex, one may compute sheaf cohomology with \Cech~ cochain complex. See \Cref{cor:Cech_equals_sheaf_cohom}.
		\item For a general $\Delta$, one can always compute the sheaf cohomology with \emph{Godement resolution} \cite[Example 8.6.15]{weibel1994introduction}. Because $X(\Delta)$ is finite, the Godement resolution gives an algorithm to compute the sheaf cohomology. 
	\end{itemize}
	
	The next lemma and corollary allow for effective computation of sheaf cohomology by \Cech~ cochains which does not require that $\Delta$ is combinatorially dualizable.
	\begin{Lemma}\label{lemma:one_cell_cohom_vanish}
		Assume $\Delta=\Bar{\sigma}$ is a cell complex with only one maximal cell $\sigma$. Let $\cF$ be a sheaf over $K=X(\Delta)$. Then
		\begin{equation*}
			\HH^{i}(K;\cF) = 0,~\mbox{for}~i>0.
		\end{equation*}
	\end{Lemma}
	\begin{proof}
		It is sufficient to prove that for any sheaf $\cF$ over $K$,
		\begin{equation}\label{eq:Lemma3_4_2}
			\HH^{1}(K,\cF)=0.
		\end{equation}
		This is because one can always find a flasque sheaf $\cG$ such that $\cF\to\cG$ is injective by the Godement construction
		\begin{equation*}
			\cG = \Gode(\cF) := \prod_{\alpha\in K}\cF_{\alpha}.
		\end{equation*}
		Thus, we have a short exact sequence
		\begin{equation*}
			0\to\cF\to \cG\to\cQ\to 0,
		\end{equation*}
		where $\cQ=\coker(\cF\to\cG)$. Because $\HH^{i}(K,\cG)=0$ for all $i>0$ by \Cref{lemma:flasque_sheaf_cohom_vanishes}, so
		\begin{equation}\label{eq:lemma3_4_1}
			\HH^{i+1}(K,\cF)\simeq \HH^{i}(K,\cQ),~\mbox{for}~i> 0.
		\end{equation}
		If we have proved $\HH^{i}(K,\cF)=0$ for all $\cF$ and $1\leq i\leq j$, then \eqref{eq:lemma3_4_1} implies $\HH^{j+1}(K,\cF)=0$ for all $\cF$.
		
		To prove \eqref{eq:Lemma3_4_2}, we only need to show that
		\begin{equation}\label{eq:Lemma3_4_3}
			0\to \HH^{0}(K,\cF)\to \HH^{0}(K,\cG)\to \HH^{0}(K,\cQ)\to 0
		\end{equation}
		is exact. This is true because for any sheaf $\cL$,
		\begin{equation*}
			\HH^{0}(K,\cL)=\cL(\Bar{\sigma})=\cL_{\sigma},
		\end{equation*}
		where $\sigma$ is the maximal cell of $K$. Hence, \eqref{eq:Lemma3_4_3} is equivalent to
		\begin{equation*}
			0\to \cF_{\sigma}\to\cG_{\sigma}\to\cQ_{\sigma}\to 0,
		\end{equation*}
		which is exact by the definition of $\cQ$.
	\end{proof}
	
	\begin{Corollary}\label{cor:Cech_equals_sheaf_cohom}
		Let $\Delta$ be a polyhedral complex and $X=X(\Delta)$. Let $\frakU=\{U_{\alpha} \mid \alpha\in X\}$. Then $\frakU$ is an open cover of $X$ such that
		\begin{equation*}
			\HH^{i}(X;\cF) \simeq \CechHH^{i}(\frakU;\cF), ~\mbox{for all}~i,
		\end{equation*}
		where $\CechHH^{i}(\frakU;\cF)$ is the \Cech~ cohomology of $\cF$ with respect to the open cover $\frakU$.
	\end{Corollary}
	\begin{proof}
		We will show $\frakU$ is a Leray cover of $X$. Note that in a polyhedral complex, the intersection of closure of faces is a closure of a face. Therefore, $\cap_{\alpha_{i}}U_{\alpha_{i}}=U_{\beta}$ for some $\beta\in\Delta$. Hence, it suffices to show that $\HH^{i}(U_{\alpha};\cF)=0$ for each $\alpha\in\Delta$. This is true 
		by \Cref{lemma:one_cell_cohom_vanish}.
	\end{proof}
	
	\begin{Remark}
		In practice, we apply \Cref{cor:Cech_equals_sheaf_cohom} together with \Cref{lemma:Grothendieck_vanishing_Thm}. Since $\HH^{i}(X;\cF)=0$ for $i>n$, we only need the $(n+1)$-th truncation of the \Cech~complex to compute the sheaf cohomology. 
	\end{Remark}
	
	\subsection{Flasqueness and existence of local bases}\label{subsection:flasqueness_and_local_bases}
	Let $\Delta$ be a cell complex and let $\cF$ be a sheaf over $X=X(\Delta)$. 
	We define 
	\begin{equation*}
		B(\alpha):=\ker\rst_{\bar{\alpha},\partial\alpha},~\mbox{for each}~\alpha\in\Delta.
	\end{equation*}
	
	\begin{Lemma}\label{lemma:bubble_decomposition}
		Assume $\Delta$ is finite. If $\cF$ is a flasque sheaf over $X=X(\Delta)$, then for any open subset $U\subseteq X$,
		\begin{equation}\label{eq:bubble_deomposition}
			\cF(U)\simeq\bigoplus_{\alpha\in U}B(\alpha)
		\end{equation}
		as vector spaces. Moreover, the isomorphisms are compatible with restriction maps, i.e. 
		\begin{equation*}
			\begin{tikzcd}
				\cF(U) \arrow[r, "\simeq"] \arrow[d, "{\rst_{U,U'}}"] & \oplus_{\alpha\in U}B(\alpha) \arrow[d] \\
				\cF(V) \arrow[r, "\simeq"]                            & \oplus_{\alpha\in V}B(\alpha)          
			\end{tikzcd}
		\end{equation*}
		commutes
	\end{Lemma}
	\begin{proof}
		Let $\dim_{\Delta}U$ be the dimension of $U$ as a subcomplex of $\Delta$. We prove the lemma by performing an induction on $\dim_{\Delta} U$.
		
		If $\dim_{\Delta} U=0$, then it only contains finite number of vertices. In this case, it is clear \eqref{eq:bubble_deomposition} holds.
		
		Now assume \eqref{eq:bubble_deomposition} holds for all open subsets $Y\subseteq X$ with $\dim_{\Delta}Y\leq i$. Assume $\dim_{\Delta}U=i+1$. Let $U^{\leq i}\subseteq U$ be the open subset corresponding to the $i$-skeleton of $U$ in $\Delta$. Then we have a chain
		\begin{equation*}
			U^{\leq i}\subseteq V_{1}\subseteq \dots \subseteq V_{m}\subseteq U
		\end{equation*}
		by adding one $(i+1)$-cell at each step. Thus, it suffices to prove following claim.
		\begin{Claim}Assume that as subcomplexes of $\Delta$, $U$ is obtained by attaching one $(i+1)$-cell $\sigma$ to $U'$, such that $\dim_{\Delta}U'\leq i+1$. If \eqref{eq:bubble_deomposition} holds for $U'$, then it also holds for $U$.
		\end{Claim}
		To prove the claim, note that $U\cap \Bar{\sigma}=\partial\sigma$, and hence
		\begin{equation*}
			0\to \cF(U)\to\cF(U')\oplus\cF(\Bar{\sigma})\to \cF(\partial\sigma)\to 0
		\end{equation*}
		is a short exact sequence of vector spaces by \Cref{cor:mv_lower_alexandrov}. Therefore,
		\begin{equation*}
			\cF(U)\simeq \cF(U')\oplus B(\sigma)\simeq \bigoplus_{\alpha\in U}B(\alpha),
		\end{equation*}
		and the isomorphism is compatible with the restriction map $\rst_{U,U'}:\cF(U)\to \cF(U')$. 
		This completes the induction step.
	\end{proof}
	Recall that for a space of functions $F$ over $\Delta$, a basis $\Phi$ of $F$ is called \emph{local}, if $\sff\in \Phi$ implies that $\supp \sff\subseteq \st(\alpha)$ for some $\alpha\in\Delta$.
	
	\begin{Corollary}\label{cor:flasqueness_local_bases}
		Let $\Delta$ be a finite cell complex, and let $\cF$ be a sheaf over $X=X(\Delta)$. Assume $\cF(\overline{\st(\alpha)})$ is a space of functions over $\overline{\st(\alpha)}$ for each $\alpha\in \Delta$. If $\cF$ is flasque, then there exists a local basis of $\cF(X)$. 
		
		Conversely, if a space of functions $F(X)$ over $X$ admits a local basis $\Phi$, then there is a flasque sheaf $\cF$ over $X$ such that $\cF(X)=F(X)$.
	\end{Corollary}
	\begin{proof}
		For $\alpha\in X$, let $Y=\overline{\st(\alpha)}$. If $\sff$ is in the kernel of 
		\begin{equation*}
			\rst_{Y,\partial Y}:\cF(Y)\to \cF(\partial Y),
		\end{equation*}
		then $\sff$ vanishes on the boundary of $Y$, and so we may extend $\sff$ by $0$ to be a function over the whole $X$. This gives us a linear map $\varepsilon: \ker\rst_{Y,\partial Y}\to \cF(X)$. Denote the image of $\varepsilon$ by $\Theta_{\alpha}$. Then 
		\begin{equation*}
			\Theta_{\alpha}\subseteq \Gamma_{\st(\alpha)}(X;\cF) := \{\supp \sff\subseteq\st_{\Delta}(\alpha)\mid \sff\in\cF(X)\}
		\end{equation*}
		By \Cref{lemma:bubble_decomposition}, we have
		\begin{equation*}
			\Theta_{\alpha}\simeq \bigoplus_{\beta\in\st_{\Delta}(\alpha)}B(\beta).
		\end{equation*}
		
		A local basis of $\cF(X)$ can be constructed as follows: fix a basis $\Phi(\sigma)$ of $\Theta_{\sigma}$ for each maximal face $\sigma$ in $\Delta$. Because $\Theta_{\sigma}\simeq B(\sigma)$, $\Phi(\sigma)$ is a basis for $B(\sigma)$. For a face $\alpha\in \Delta$, assume $\Phi(\beta)$ is fixed for each $\beta\in\st_{\Delta}(\alpha)\setminus\{\alpha\}$. Then we can choose a basis $\Tilde{\Phi}(\alpha)$ for $\Theta_{\alpha}$ by extending $\coprod_{\beta\in \st_{\Delta}(\alpha)\setminus\{\alpha\}}\Phi(\beta)$, then $\Phi(\alpha)=\Tilde{\Phi}(\alpha)\setminus\coprod_{\beta\in \st_{\Delta}(\alpha)\setminus\{\alpha\}}\Phi(\beta)$. Hence, $\Phi(\alpha)$ is a basis for $B(\alpha)$. In this way, we obtain a basis $\Phi(\alpha)$ for each $B(\alpha)$ such that every $\sff\in\Phi(\alpha)$ satisfies $\supp \sff\subseteq \st(\alpha)$. Hence, the union $\coprod_{\alpha\in\Delta}\Phi(\alpha)$ is a local basis of $\cF(X)$.
		
		Conversely, if $\Phi$ is a local basis for $F(X)$, then we can define
		\begin{equation*}
			\Phi_{\alpha} :=\{\sff\in\Phi \mid \alpha ~\mbox{is the maximal face in}~\Delta~\mbox{such that}~\supp\sff\subseteq\st(\alpha)\}\subseteq\Phi.
		\end{equation*}
		Thus, $\Phi=\coprod_{\alpha\in\Delta}\Phi_{\alpha}$. Let $B(\alpha) = \Span\Phi_{\alpha}$ and define a sheaf $\cF$ over $X$ by
		\begin{equation*}
			\cF(U) = \prod_{\alpha\in U}B(\alpha),~\mbox{for each open subset}~U.
		\end{equation*}
		The restriction map $\rst_{U,V}$ is the natural projection $\prod_{\alpha\in U}B(\alpha)\to\prod_{\beta\in V}B(\beta)$. One may verify that $\cF$ satisfies the gluing axiom, and hence it is a sheaf. It is also clear that every restriction map is surjective, so $\cF$ is flasque.
	\end{proof}
	\begin{Remark}
		Warning: Given a sheaf $\cF$ over $X$ such that $\cF(X)$ is a space of functions that admits a local basis $\Phi$, the above corollary does NOT imply that the flasque sheaf $\cF'$ constructed from $\Phi$ equals $\cF$. In particular, $\cF(X)$ has a local basis does not mean $\cF$ is flasque. 
	\end{Remark}
	
	\section{Applications on the theory of splines}
	\subsection{Sheaves for splines}
	In this section, we construct sheaves whose global sections form a spline space with mixed smoothness. We assume $\Delta$ is a pure $n$-dimensional polyhedral complex in $\RR^{n}$ and $X=X(\Delta)$.
	\begin{Construction}
		Let $\bm r = \{r_{\alpha}\mid \alpha\in\Delta,~r_{\alpha}\in\NN\}$ be the \emph{smoothness distribution} and $k\in \NN$ be the degree. Let $\sfS=\RR[x_{0},x_{1},\dots,x_{n}]$. For each face $\alpha\in X$, let $\idealJ(\alpha)=\idealJ(\alpha;\bm r)$ in \eqref{eq:def_J}.
		Define \emph{Billera sheaves} $\cC^{\bm r}$ and $\cC^{\bm r}_{k}$ by the assignment
		\begin{equation*}
			\cC^{\bm r}_{\alpha}:=\sfS/\idealJ(\alpha)~\mbox{for each}~\alpha\in X
		\end{equation*}
		and
		\begin{equation*}
			\cC^{\bm r}_{k,\alpha}:=(\cC^{\bm r}_{\alpha})_{\leq k},
		\end{equation*}
		and natural restriction maps
		\begin{equation*}
			\rst_{\alpha,\beta}:\cC^{\bm r}_{\alpha}\to\cC^{\bm r}_{\beta}~\mbox{for}~\beta\subseteq\alpha,
		\end{equation*}
		inducing
		\begin{equation*}
			\rst_{\alpha,\beta}:\cC^{\bm r}_{k,\alpha}\to\cC^{\bm r}_{k,\beta}~\mbox{for}~\beta\subseteq\alpha,
		\end{equation*}
		
		To define BSS sheaves, we take
		\begin{equation}\label{eq:BSS_ideals2}
			\begin{split}
				\Tilde{\idealJ}(\tau;\bm r) = \bigcap_{\beta\subseteq\tau}\idealI(\beta;\bm r),~\mbox{for}~\tau\in\Delta_{n-1},\\
				\Tilde{\idealJ}(\alpha;\bm r) = \sum_{\alpha\subseteq\tau,\tau\in\Delta_{n-1}}\idealJ(\tau;\bm r),~\mbox{for}~\alpha\in\Delta_{\leq n-2}.
			\end{split}
		\end{equation}
		Note that the above definition coincide with \eqref{eq:BSS_ideals} for all $\alpha\in\Delta^{\circ}$.
		We define \emph{BSS sheaves} $\cS^{\bm r}$ and $\cS^{\bm r}_{k}$ by assignment
		\begin{equation*}
			\cS^{\bm r}_{\alpha}:= \sfS/\Tilde{\idealJ}(\alpha)~\mbox{for each}~\alpha\in \Delta,
		\end{equation*}
		and
		\begin{equation*}
			\cS^{\bm r}_{k,\alpha}:=(\cS^{\bm r}_{\alpha})_{\leq k},
		\end{equation*}
		and natural restriction maps
		\begin{equation*}
			\rst_{\alpha,\beta}:\cS^{\bm r}_{\alpha}\to\cS^{\bm r}_{\beta}~\mbox{for}~\beta\subseteq\alpha,
		\end{equation*}
		inducing
		\begin{equation*}
			\rst_{\alpha,\beta}:\cS^{\bm r}_{k,\alpha}\to\cS^{\bm r}_{k,\beta}~\mbox{for}~\beta\subseteq\alpha.
		\end{equation*}
	\end{Construction}
	\begin{Lemma}
		Let $\Delta'$ be a pure $n$-dimensional subcomplex of $\Delta$ and let $U\subseteq X$ be the open subset of $X$ corresponding to $\Delta'$. Then $\SSp^{\bm r}(\widehat{\Delta'})\simeq \cC^{\bm r}(U)$ and hence $\SSp^{\bm r}_{k}(\Delta')\simeq \cC^{\bm r}_{k}(U)$. In particular, $\SSp^{\bm r}(\widehat{\Delta})\simeq \cC^{\bm r}(X)$ and $\SSp^{\bm r}_{k}(\Delta)\simeq \cC^{\bm r}_{k}(X)$. 
		
		If in addition, $\Delta'$ is hereditary, then we also have $\SSp^{\bm r}(\widehat{\Delta'})\simeq \cS^{\bm r}(U)$ and $\SSp^{\bm r}_{k}(\Delta')\simeq \cS^{
			\bm r}_{k}(U)$. In particular, if $\Delta'$ is hereditary, then $\SSp^{\bm r}(\widehat{\Delta})\simeq \cS^{\bm r}(X)$ and $\SSp^{\bm r}_{k}(\Delta)\simeq \cS^{\bm r}_{k}(X)$. 
	\end{Lemma}
	\begin{proof}
		We first prove for Billera sheaves $\cC^{\bm r}$ and $\cC^{\bm r}_{k}$. Consider the open cover $\{U_{\alpha}\mid \alpha\in \Delta'\}$ of $U$. Note that $\cC^{\bm r}(U)$ is the kernel of 
		\begin{equation*}
			\phi:\prod_{\sigma\in \Delta'_{n}}\cC^{\bm r}(U_{\sigma})\to\prod_{\sigma,\tau\in \Delta'_{n}}\cC^{\bm r}(U_{\sigma}\cap U_{\tau}).
		\end{equation*}
		For each pair $\sigma,\tau\in\Delta'_{n}$, there is a cell $\eta\in\Delta'$ such that $\Bar{\eta}=\Bar{\sigma}\cap\Bar{\tau}$. In this case,
		\begin{equation*}
			\cC^{\bm r}(U_{\alpha}\cap U_{\beta})=\cC^{\bm r}(U_{\eta})=\sfS/\idealJ(\eta;\bm r).
		\end{equation*}
		Since $U_{\alpha}=\Bar{\alpha}$ and $U_{\alpha}\cap U_{\beta}=\Bar{\alpha}\cap\Bar{\beta}$, $\sff\in\ker\phi$ if and only if $\sff|_{\sigma}\in \sfS$ for each $\sigma\in\Delta'_{n}$ and $\sff$ satisfies the cofactor criterion $\sff|_{\sigma}-\sff|_{\tau}\in\idealJ(\eta;\bm r)$ for each pair $\sigma,\tau\in\Delta'_{n}$. This implies $\ker\phi = \SSp^{\bm r}(\widehat{\Delta'})$. Therefore, $\cC^{\bm r}(U)\simeq \SSp^{\bm r}(\widehat{\Delta'})$.
		
		The equations for BSS sheaves $\cS^{\bm r}$ and $\cS^{\bm r}_{k}$ follow by the same argument, noticing that when $\Delta'$ is hereditary, $\sff$ satisfies the cofactor criterion if and only if $\sff\in\Tilde{\idealJ}(\alpha;\bm r)$.
	\end{proof}
	\begin{Proposition}\label{prop:sheaf_coh_equals_Billera}
		Assume $\Delta$ is a finite pure $n$-dimensional hereditary polyhedral complex, then the ordinary cochain complex $\bfC^{\bullet}(X;\cC^{\bm r})$ is isomorphic to Billera's complex,
		\begin{equation}\label{eq:ordinary_cochains_equal_Billera}
			\bfC^{\bullet}(X;\cC^{\bm r})\simeq \bfB^{\bm r}(\Delta)[n],
		\end{equation}
		and hence 
		\begin{equation*}
			\HH^{p}(X;\cC^{\bm r})\simeq \HH_{n-p}(\bfB^{\bm r}(\Delta))~\mbox{for each}~0\leq p\leq n.
		\end{equation*}
		Similarly, 
		\begin{equation}
			\bfC^{\bullet}(X;\cS^{\bm r})\simeq \BSS^{\bm r}(\Delta)[n],
		\end{equation}
		and hence 
		\begin{equation*}
			\HH^{p}(X;\cS^{\bm r})\simeq \HH_{n-p}(\BSS^{\bm r}(\Delta))~\mbox{for each}~0\leq p\leq n.
		\end{equation*}
	\end{Proposition}
	\begin{proof}
		We only prove for Billera's sheaves, because the result for BSS sheaves will follow by the same argument. By \Cref{lemma:ordinary_cochains_Delta}, $\bfC^{\bullet}(X;\cC^{\bm r})$ is of the form
		\begin{equation*}
			0\to \bigoplus_{\sigma\in\Delta_{n}}\cC^{\bm r}_{\sigma}\xrightarrow{\delta^{0}}\bigoplus_{\tau\in\Delta^{\circ}_{n-1}}\cC^{\bm r}_{\tau}\xrightarrow{\delta^{1}}\dots\xrightarrow{\delta^{n-1}}\bigoplus_{\gamma\in\Delta^{\circ}_{0}}\cC^{\bm r}_{\gamma}\to 0.
		\end{equation*}
		Hence, $\bfC^{p}(X;\cC^{\bm r})\simeq \bfB^{\bm r}(\Delta)_{n-p}$ for each $0\leq p\leq n$. In Billera's complex, the differential $\partial$ is induced by the differential of the relative complex $\bfC(\Delta,\partial\Delta)$. One may check that
		\begin{equation*}
			\begin{tikzcd}
				C^{p}(X;\cC^{\bm r}) \arrow[r, "\delta^{p}"] \arrow[d, "="] & C^{p}(X;\cC^{\bm r}) \arrow[d, "="] \\
				B^{\bm r}_{n-p}(\Delta) \arrow[r, "\partial_{n-p}"]         & B^{\bm r}_{n-p-1}(\Delta)          
			\end{tikzcd}
		\end{equation*}
		commutes for each $p$. Thus, \eqref{eq:ordinary_cochains_equal_Billera} holds.
	\end{proof}
	
	\begin{Example}
		\begin{figure}[h]
			\centering
			\begin{tikzpicture}
				\tikzstyle{vertex}=[circle, draw, scale = 0.25]
				\tikzstyle{labels}=[label=right:$\gamma$ ]
				\fill[color=black!5](-1.5,0) -- (0,0) -- (0,1.5) -- cycle;
				\fill[color=black!5](0,-1.5) -- (0,0) -- (1.5,0) -- cycle;
				\foreach \place/\x in {{(0,0)/0},{(0,1.5)/1},{(-1.5,0)/2},{(0,-1.5)/3},{(1.5,0)/4}}
				\node[vertex] (a\x) at \place {};
				\foreach \place/\x in {{(0,0.2)/5}}
				\node[labels] (a\x) at \place {};
				\path[thick] (a0) edge (a1);
				\path[thick] (a0) edge (a2);
				\path[thick] (a0) edge (a3);
				\path[thick] (a0) edge (a4);
				\path[thick] (a1) edge (a2);
				\path[thick] (a3) edge (a4);
			\end{tikzpicture}
			\caption{A simplicial complex whose underlying space has a pinch point}
			\label{fig:pinch}
		\end{figure}
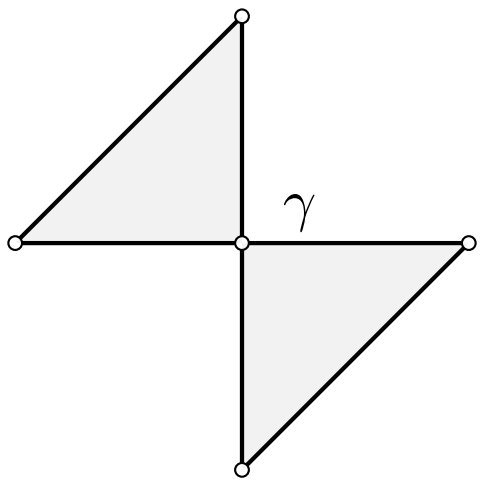
		Let $\Delta$ be the simplicial complex as in \Cref{fig:pinch}. It has two faces, connected at one vertex. In this case, $\Delta$ is not hereditary. The top homology of Billera's complex does not give the space of splines. 
		
		On the other hand, we still have $\HH^{0}(X(\Delta);\cC^{\bm r})\simeq\SSp^{\bm r}(\widehat{\Delta})$. We may compute $\HH^{\bullet}(X(\Delta);\cC^{\bm r})$ via \Cech~cochains
		\begin{equation*}
			\sfS\oplus\sfS\xrightarrow{\delta^{0}}\sfS/\idealJ(\gamma;\bm r)\xrightarrow{\delta^{1}}0.
		\end{equation*}
		Hence, 
		\begin{equation*}
			\HH^{0}(X(\Delta);\cC^{\bm r})=\ker\delta^{0},~\HH^{1}(X(\Delta);\cC^{\bm r})=\coker\delta^{0}=0,
		\end{equation*}
		and
		\begin{equation*}
			\HH^{i}(X(\Delta);\cC^{\bm r})=0,~\mbox{for}~i\geq 2.
		\end{equation*}
		
		Now, take the uniform smoothness distribution ${\bm r} = r = 1$. We will see $\cS^{1}(X)\neq \SSp^{1}(\Delta)$. Indeed,
		\begin{equation*}
			\idealJ(\gamma;\bm r) = \ideal{x^{2},xy,y^{2}}~\mbox{and}~\Tilde{\idealJ}(\gamma;\bm r) =\ideal{x^{2},y^{2}}.
		\end{equation*}
		Hence, the function $(0,xy)\in \cC^{1}(X)\simeq \SSp^{1}(\Delta)$, but $(0,xy)\not\in\cS^{1}(X)$. 
	\end{Example}
	
	\begin{figure}[h]
		\centering
		\begin{tikzpicture}
			\tikzstyle{vertex}=[circle, draw, scale = 0.25]
			\tikzstyle{labels}=[label=right:$\gamma$ ]
			\fill[color=black!5] (0,0) -- (0,2) -- (-1.7,-1) -- cycle;
			\fill[color=black!5] (0,0) -- (-1.7,-1) -- (1.7,-1) -- cycle;
			\fill[color=black!5] (0,0) -- (1.7,-1) -- (0,2) -- cycle;
			\foreach \place/\x in {{(0,0)/0},{(0,2)/1},{(-1.7,-1)/2},{(1.7,-1)/3}}
			\node[vertex] (a\x) at \place {};
			\foreach \place/\x in {{(0,0.2)/5}}
			\node[labels] (a\x) at \place {};
			\path[thick,red] (a0) edge (a1);
			\path[thick,red] (a0) edge (a2);
			\path[thick,red] (a0) edge (a3);
			\path[thick,blue] (a1) edge (a2);
			\path[thick,blue] (a1) edge (a3);
			\path[thick,blue] (a2) edge (a3);
		\end{tikzpicture}
		\caption{Some subcomplexes with codimension $>0$}
		\label{fig:subcomplexes}
	\end{figure}
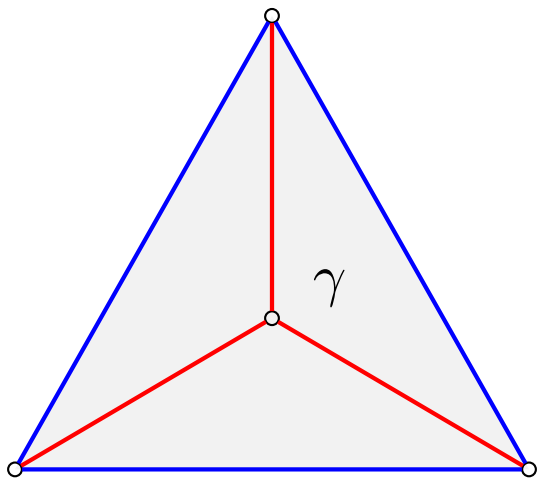
	\begin{Example}
		Let $\Delta$ be the configuration as in \Cref{fig:subcomplexes}. Let $\Delta'\subseteq\Delta$ be the subcomplex formed by the three interior edges and let $\Delta''\subseteq \Delta$ be the subcomplex formed by the three boundary edges. Then the \Cech~cochain complex of $X(\Delta')$ is
		\begin{equation*}
			\bigoplus_{i=1,2,3}\sfS/\idealJ(\varepsilon_{i})\xrightarrow{\delta^{0}}\left(\sfS/\idealJ(\gamma;\bm r)\right)^{3}\xrightarrow{\delta^{1}}\sfS/\idealJ(\gamma;\bm r)\to 0.
		\end{equation*}
		This complex is quasi-isomorphic to
		\begin{equation*}
			\bigoplus_{i=1,2,3}\sfS/\idealJ(\varepsilon_{i})\xrightarrow{\begin{pmatrix}1 & -1 & 0\\0&1&-1\end{pmatrix}}\left(\sfS/\idealJ(\gamma;\bm r)\right)^{2}\to 0.
		\end{equation*}
		The \Cech~cochain complex of $X(\Delta'')$ is
		\begin{equation*}
			\bigoplus_{i=1,2,3}\sfS/\idealJ(\varepsilon_{i})\xrightarrow{\delta^{0}}\left(\sfS/\idealJ(\gamma;\bm r)\right)^{3}\to 0.
		\end{equation*}
		One may compute the sheaf cohomology $\HH^{\bullet}(X(\Delta');\cC^{\bm r})$ and $\HH^{\bullet}(X(\Delta'');\cC^{\bm r})$ using the above \Cech~ cochains. In this example, neither $\HH^{0}(X(\Delta');
		\cC^{\bm r})$ nor $\HH^{0}(X(\Delta'');\cC^{\bm r})$ corresponds to a spline space, but they can still be useful when one considers Mayer-Vietories sequences.
	\end{Example}
	
	\subsection{Extension and cohomology with support}
	Let $\Delta\subseteq \Delta'$ be pure $n$-dimensional polyhedral complexes, such that both $|\Delta|$ and $|\Delta'|$ are $n$-manifolds.
	\begin{Question}
		What is the relationship between $\SSp^{\bm r}(\widehat{\Delta'})$ and $\SSp^{\bm r}(\widehat{\Delta})$?
	\end{Question}
	To study this problem within the sheaf theory framework, let $X = X(\Delta')$, $U=X(\Delta)$, and $Z = X\setminus U$. Let $\cS^{\bm r}$ be the BSS sheaf on $X$. Then $\cS^{\bm r}|_{U}$ is the BSS sheaf on $U$.
	By \Cref{lemma:cohomology_with_support}, we have the long exact sequence
	\begin{equation*}
		\begin{split}
			0\to \Gamma_{Z}(X;\cS^{\bm r})\to \Gamma(X;\cS^{\bm r})\to \Gamma(U;\cS^{\bm r}|_{U})\to \HH^{1}_{Z}(X;\cS^{\bm r})\to\dots
		\end{split}
	\end{equation*}
	Hence, the obstruction of extending splines over $\Delta$ to those on $\Delta'$ is controlled by $\HH^{1}_{Z}(X;\cS^{\bm r})$.
	
	Assume the BSS complex $\BSS^{\bm r}(\Delta)$ is of the form
	\begin{equation*}
		\BSS^{\bm r}(\Delta): E_{n}\xrightarrow{\partial_{n}} E_{n-1}\xrightarrow{\partial_{n-1}}\dots \xrightarrow{\partial_{1}}E_{0}.
	\end{equation*}
	Then we can write 
	\begin{equation*}
		\BSS^{\bm r}(\Delta'): E_{n}\oplus G_{n}\xrightarrow{\Tilde{\partial}_{n}} E_{n-1}\oplus G_{n-1}\xrightarrow{\Tilde{\partial}_{n-1}}\dots \xrightarrow{\Tilde{\partial}_{1}}E_{0}\oplus G_{0},
	\end{equation*}
	where
	\begin{equation*}
		\begin{split}
			G_{n}= \bigoplus_{\sigma\in \Delta'_{n}\setminus\Delta_{n}}\sfS~\mbox{and}~ G_{i}=\bigoplus_{\alpha\in\Delta'^{\circ}_{i}\setminus\Delta^{\circ}_{i}} \sfS/\Tilde{\idealJ}(\alpha;\bm r)~\mbox{for}~0\leq i\leq n-1,
		\end{split}
	\end{equation*}
	and
	\begin{equation*}
		\Tilde{\partial}_{i} = \begin{pmatrix}
			\partial_{i} & 0\\
			\psi_{i} & \phi_{i}.
		\end{pmatrix}
	\end{equation*}
	Hence, 
	\begin{equation*}
		\Tilde{\partial}_{i+1}\circ\Tilde{\partial}_{i} = 0 \iff \psi_{i-1}\circ\partial_{i}+\phi_{i-1}\circ\psi_{i} = 0~\mbox{and}~\phi_{i-1}\circ\phi_{i} = 0.
	\end{equation*}
	\begin{Proposition}\label{prop:extension}
		Let $\bfG$ be the complex
		\begin{equation*}
			\bfG: G_{n}\xrightarrow{\phi_{n}} G_{n-1}\xrightarrow{\phi_{n-1}}\dots\xrightarrow{\phi_{1}}G_{0},
		\end{equation*}
		where $G_{i}$'s and $\phi_{i}$'s are defined as above. Then
		\begin{equation*}
			\HH_{Z}^{i}(X;\cS^{\bm r})\simeq \HH_{n-i}(\bfG)~\mbox{for}~0\leq i\leq n.
		\end{equation*}
	\end{Proposition}
	\begin{proof}
		Let $\bfM$ be the mapping cone of the projection map $\BSS(\Delta')\to\BSS(\Delta)$. By \Cref{cor:cohom_support_cone}, $\HH_{Z}^{i}(X;\cF)\simeq \HH_{n-i}(\bfM[-1])$. Note that $\bfM$ is of the form
		\begin{equation*}
			\bfM:~\begin{split}
				E_{n}\oplus G_{n}&\xrightarrow{\delta^{0}} E_{n}\oplus E_{n-1}\oplus G_{n-1}\\&\xrightarrow{\delta^{1}}E_{n-1}\oplus E_{n-2}\oplus G_{n-2}\xrightarrow{\delta^{2}}\dots\\&\xrightarrow{\delta^{n-1}} E_{1}\oplus E_{0}\oplus G_{0}\xrightarrow{\delta^{n}} E_{0},
			\end{split}
		\end{equation*}
		where
		\begin{equation*}
			\begin{split}
				\delta^{0}=\begin{pmatrix}
					I & 0\\
					\partial_{n} & 0\\
					\psi_{n} & \phi_{n}
				\end{pmatrix}, ~&\delta^{i} = \begin{pmatrix}
					\partial_{n-i} & (-1)^{i}I & 0\\
					0 & \partial_{n-i-1} & 0\\
					0 & \psi_{n-i} & \phi_{n-i}
				\end{pmatrix}~\mbox{for}~1\leq i\leq n-1 \\~\mbox{and}~ &\delta^{n} = \begin{pmatrix}
					\partial_{1} & (-1)^{n}I & 0
				\end{pmatrix}.
			\end{split}
		\end{equation*}
		For $0\leq i\leq n-1$, let 
		\begin{equation*}
			P_{i} = \begin{pmatrix}
				I & 0 & 0\\
				(-1)^{i}\partial_{n-i} & I & 0\\
				(-1)^{i}\psi_{n-i} & 0  & I
			\end{pmatrix}
		\end{equation*}
		be an automorphism on $E_{i}\oplus E_{i-1}\oplus G_{i-1}$. Its inverse
		\begin{equation*}
			P_{i}^{-1} = \begin{pmatrix}
				I & 0 & 0\\
				(-1)^{i+1}\partial_{n-i} & I & 0\\
				(-1)^{i+1}\psi_{n-i} & 0  & I
			\end{pmatrix}.
		\end{equation*}
		We may compute that
		\begin{equation*}
			\begin{split}
				P_{0}\delta^{0}=\begin{pmatrix}
					I & 0\\
					0 & 0 \\
					0 & \phi_{n}
				\end{pmatrix}, ~P_{i}\delta^{i}P_{i-1}^{-1} = \begin{pmatrix}
					0 & (-1)^{i}I & 0\\
					0 & 0 & 0\\
					0 & 0 & \phi_{n-i}
				\end{pmatrix},~\mbox{for}~1\leq i\leq n-1,\\
				\mbox{and}~\delta^{n}P_{n-1}^{-1} = \begin{pmatrix}
					0 & (-1)^{n}I & 0
				\end{pmatrix}.
			\end{split}
		\end{equation*}
		Therefore, $\bfM[-1]$ is quasi-isomorphic to
		\begin{equation*}
			G_{n}\xrightarrow{\phi_{n}} G_{n-1}\xrightarrow{\phi_{n-1}}\dots\xrightarrow{\phi_{1}} G_{0}.
		\end{equation*}
	\end{proof}
	
	\begin{Example}
		In \cite{dipasquale2024restriction}, DiPasquale studied the relationship between splines on planar triangulations $\Delta$ and on $\Delta^{\sigma}$, where $\Delta^{\sigma}$ is obtained by adding a single triangle $\sigma$ which meets $\Delta$ at one edge (in which case $\sigma$ is called a \emph{flap}) or two edges (in which case $\sigma$ is called a \emph{fill}). 
		\begin{figure}[h]
			\centering
			\begin{tikzpicture}
				\tikzstyle{vertex}=[circle, draw, scale = 0.25]
				\tikzstyle{label_gamma}=[label=left:$\gamma$ ]
				\tikzstyle{label_dots}=[label=right:$\dots$ ]
				\tikzstyle{label_sigma}=[label=right:$\sigma$ ]
				\tikzstyle{label_epsilon1}=[label=above:$\varepsilon_{1}$]
				\tikzstyle{label_epsilon2}=[label=below:$\varepsilon_{2}$]
				\fill[color=black!15] (0,0) -- (1.7,1) -- (1.7,-1) -- cycle;
				\fill[color=black!5] (0,0) -- (1.7,1) -- (0.2,2) -- (0.2,2) -- (-2,1.5) -- (-2,-1.5) -- (-0.5,-2) -- (1.7,-1) -- cycle;
				\foreach \place/\x in {{(0,0)/0},{(1.7,1)/1},{(1.7,-1)/2},{(0.2,2)/3},{(-0.5,-2)/4}}
				\node[vertex] (a\x) at \place {};
				\foreach \place/\x in {{(0,0)/5}}
				\node[label_gamma] (a\x) at \place {};
				\node[label_dots] at (-3,0) {};
				\node[label_sigma] at (0.7,0) {};
				\node[label_epsilon1] at (0.7,0.3) {};
				\node[label_epsilon2] at (0.7,-0.3) {};
				\path[very thick] (a0) edge (a1);
				\path[very thick] (a0) edge (a2);
				\path[thick] (a0) edge (a3);
				\path[thick] (a0) edge (a4);
				\path[very thick] (a1) edge (a2);
				\path[thick] (a1) edge (a3);
				\path[thick] (a2) edge (a4);
				\draw[thick] (a0) -- (-2,1.5);
				\draw[thick] (a0) -- (-2,-1.5);
			\end{tikzpicture}
			\caption{A fill}
			\label{fig:fill}
		\end{figure}
		
		Using the labels as in \Cref{fig:fill}, one of the results in \cite{dipasquale2024restriction} is that the sequence
		\begin{equation}\label{eq:seq_dipasquale}
			0\to \ideal{\ell_{\varepsilon_{1}}^{r+1}\cdot\ell_{\varepsilon_{2}}^{r+1}}\to\SSp^{r}(\widehat{\Delta^{\sigma}})\to \SSp^{r}(\widehat{\Delta})\to \frac{\Tilde{\idealJ}(\gamma;r)}{\ideal{\ell_{\varepsilon_{1}}^{r+1},\ell_{\varepsilon_{2}}^{r+1}}}
		\end{equation}
		is exact.
		
		In the sheaf theory framework, we take $X=X(\Delta^{\sigma})$, $U=X(\Delta)$ and $Z=X\setminus U$. Then the sequence
		\begin{equation}\label{eq:seq_local_supp}
			0\to \Gamma_{Z}(X;\cS^{r})\to \SSp^{r}(\widehat{\Delta^{\sigma}})\to \SSp^{r}(\widehat{\Delta})\to\HH_{Z}^{1}(X;\cS^{r})
		\end{equation}
		is exact. 
		By \Cref{prop:extension}, $\HH_{Z}^{i}(X;\cS^{r})$ is the homology of
		\begin{equation*}
			\bfG: \sfS\xrightarrow{\phi_{2}=\begin{pmatrix}
					1\\1
			\end{pmatrix}}\sfS/\Tilde{\idealJ}(\varepsilon_{1};r)\oplus\sfS/\Tilde{\idealJ}(\varepsilon_{2};r)\xrightarrow{\phi_{1}=\begin{pmatrix}
					1&-1
			\end{pmatrix}}\sfS/\Tilde{\idealJ}(\gamma;r).
		\end{equation*}
		In particular,
		\begin{equation*}
			\Gamma_{Z}(X;\cS^{r}) \simeq \ker \phi_{2} = \ideal{\ell_{\varepsilon_{1}}^{r+1}\cdot\ell_{\varepsilon_{2}}^{r+1}}.
		\end{equation*}
		On the other hand, we have a commutative diagram
		
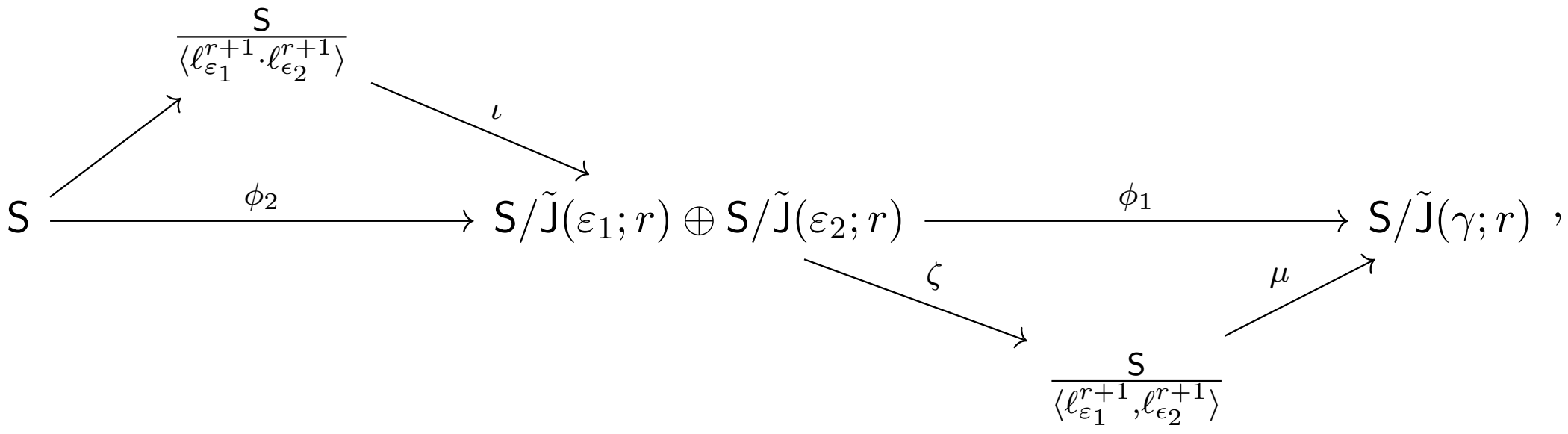
\begin{equation*}
			\begin{tikzcd}
				& \frac{\sfS}{\ideal{\ell_{\varepsilon_{1}}^{r+1}\cdot\ell_{\epsilon_{2}}^{r+1}}} \arrow[rd, "\iota"] &                                                  &                                                                                                 &       \\
				\sfS \arrow[rr, "\phi_{2}"] \arrow[ru] &                                                                                                     & \sfS/\Tilde{\idealJ}(\varepsilon_{1};r)\oplus\sfS/\Tilde{\idealJ}(\varepsilon_{2};r) \arrow[rr, "\phi_{1}"] \arrow[rd, "\zeta"] &                                                                                                 & \sfS/\Tilde{\idealJ}(\gamma;r) \\
				&                                                                                                     &                                                  & {\frac{\sfS}{\ideal{\ell_{\varepsilon_{1}}^{r+1},\ell_{\epsilon_{2}}^{r+1}}}} \arrow[ru, "\mu"] &      
			\end{tikzcd},
		\end{equation*}
		where $\ker\zeta=\im\iota$ and $\zeta$ is surjective. Hence, 
		\begin{equation*}
			\HH_{Z}^{1}(X;\cS^{r})\simeq\frac{\ker\phi_{1}}{\im\phi_{2}}\simeq \frac{\ker (\mu\circ\zeta)}{\im\iota}\simeq \frac{\ker(\mu\circ\zeta)}{\ker \zeta}.
		\end{equation*}
		Since $\ker\mu \simeq \frac{\Tilde{\idealJ}(\gamma;r)}{\ideal{\ell_{\varepsilon_{1}}^{r+1},\ell_{\varepsilon_{2}}^{r+1}}}$, $\zeta$ induces an isomorphism
		\begin{equation*}
			\HH_{Z}^{1}(X;\cS^{r})\simeq \frac{\Tilde{\idealJ}(\gamma;r)}{\ideal{\ell_{\varepsilon_{1}}^{r+1},\ell_{\varepsilon_{2}}^{r+1}}}.
		\end{equation*}
		Therefore, the two sequences \eqref{eq:seq_dipasquale} and \eqref{eq:seq_local_supp} are essentially the same. 
	\end{Example}

	
	\subsection{Sheaves for refinements}
	In this subsection, we assume that $\Delta$ is a pure $n$-dimensional simplicial complex. Assume $\Delta_{R}$ is a refinement of $\Delta$ obtained by applying a given splitting procedure $R$ to each $n$-simplex in $\Delta$. Our goal is to construct a sheaf $\cR$ on $X=X(\Delta)$ such that
	\begin{enumerate}
		\item[(C1)] $\cR(K_{\sigma})=\SSp^{\bm \mu}(\Bar{\sigma}_{R})$, where $\sigma_{R}$ is the refinement of $\sigma$ and $K_{\sigma}=X(\Bar{\sigma})$ for each $\sigma\in\Delta_{n}$, and
		\item[(C2)] $\cR(X) = \SSp^{\bm r,\bm \mu}(\Delta_{R})$. 
	\end{enumerate} 
	Here, $\bm r$ and $\bm \mu$ are smoothness distributions on the coarse mesh and on faces created by refinements, respectively.
	
	\begin{Construction}
		Let $X=X(\Delta)$. For fixed refinement $R$ and smoothness distributions $\bm r,\bm \mu$, let $\cC^{\bm r,\bm \mu}$ be the Billera sheaf on $X(\Delta_{R})$. We define the sheaf for the refinement $\cR$ by the assignment
		\begin{equation*}
			\cR_{\alpha} := \cC^{\bm r,\bm \mu}(\Bar{\alpha}_{R}),~\mbox{for each}~\alpha\in \Delta.
		\end{equation*}
		If $\beta\subseteq \alpha$, there exists a natural restriction map
		\begin{equation*}
			\rst_{\alpha,\beta}: \cC^{\bm r,\bm \mu}(\Bar{\alpha}_{R})\to \cC^{\bm r,\bm \mu}(\Bar{\beta}_{R}).
		\end{equation*}
		Hence, these data determines a sheaf $\cR$ on $X$. 
	\end{Construction}
	\begin{Lemma}
		The sheaf $\cR$ constructed above satisfies the conditions (C1) and (C2).
	\end{Lemma}
	\begin{proof}
		(C1) is satisfied by the definition of $\cR$. To prove (C2), we use the Mayer-Vietoris sequence. By the definition of a sheaf, $\cR(X)$ is isomorphic to the kernel of 
		\begin{equation*}
			\prod_{\sigma\in\Delta_{n}}\cR_{\sigma}\xrightarrow{}\prod_{\sigma,\tau\in\Delta_{n}}\cR_{\sigma\cap\tau}.
		\end{equation*}
		On the other hand, $\SSp^{\bm r,\bm \mu}(\Delta_{R})\simeq \cC^{\bm r,\bm \mu}(X(\Delta_{\sfR}))$. Because $\{\Bar{\sigma}_{R}\mid \sigma\in\Delta_{n}\}$ is an open cover of $X(\Delta_{R})$, $\cC^{\bm r,\bm \mu}(X(\Delta_{\sfR}))$ is isomorphic to the kernel of
		\begin{equation*}
			\prod_{\sigma\in\Delta_{n}}\cC^{\bm r,\bm \mu}(\Bar{\sigma}_{R})\xrightarrow{}\prod_{\sigma,\tau\in\Delta_{n}}\cC(\Bar{\sigma}_{R}\cap\Bar{\tau}_{R}).
		\end{equation*}
		Therefore, (C2) follows by the construction of the sheaf $\cR$.
	\end{proof}
	\begin{Remark}
		Please note that in general for $i>0$, $\HH^{i}(X(\Delta_{R});\cC^{\bm r,\bm \mu})\not\simeq \HH^{i}(X(\Delta);\cR)$. To see this, consider $\Delta$ is an $n$-simplex. By \Cref{lemma:one_cell_cohom_vanish}, $\HH^{i}(X(\Delta);\cR)=0$ for $i>0$. But $\HH^{>0}(X(\Delta_{R});\cC^{\bm r,\bm \mu})$ depends on the refinement and smoothness distribution.
	\end{Remark}
	
	\begin{Example}
		One may compare $\SSp^{\bm r}(\widehat{\Delta})$ and $\SSp^{\bm r,\bm \mu}(\widehat{\Delta_{R}})$ via the exact sequence
		\begin{equation*}
			0\to \cC^{\bm r}\xrightarrow{\varphi}\cR\to \cQ\to 0,
		\end{equation*}
		where $\varphi$ is given by the natural inclusion
		\begin{equation*}
			\varphi_{\alpha}: \cC^{\bm r}_{\alpha}\hookrightarrow \cR_{\alpha},~\mbox{for each}~\alpha\in\Delta.
		\end{equation*}
		Then we have the long exact sequence
		\begin{align*}
			0&\to \SSp^{\bm r}(\widehat{\Delta})\to \SSp^{\bm r,\bm \mu}(\widehat{\Delta_{R}})\to \HH^{0}(X(\Delta);\cQ)\\&\to \HH^{1}(X(\Delta),\cC^{\bm r})\to \HH^{1}(X(\Delta);\cR)\to \dots.
		\end{align*}
		If $\Delta_{R}$ is a refinement such that $\partial\sigma = \partial(\sigma_{R})$ for each $\sigma\in \Delta$, then we say this refinement is \emph{simple}. When $\Delta_{R}$ is a simple refinement of $\Delta$, we have
		\begin{equation*}
			\cQ_{\sigma}\simeq \SSp^{\bm \mu}(\Bar{\sigma}_{R})/\sfS,~\mbox{for}~\sigma\in\Delta_{n},
		\end{equation*}
		and
		\begin{equation*}
			\cQ_{\alpha} = 0,~\mbox{for}~\alpha\in\Delta_{\leq n-1}.
		\end{equation*}
		Hence, in this case,
		\begin{equation*}
			\HH^{0}(X(\Delta);\cQ)\simeq \bigoplus_{\sigma\in\Delta_{n}}\SSp^{\bm \mu}(\Bar{\sigma}_{R})/\sfS.
		\end{equation*}
		Therefore,
		\begin{equation*}
			\dim \SSp^{\bm r,\bm \mu}_{k}(\Delta_{R})\leq \dim \SSp^{\bm r}_{k}(\Delta)+\dim \SSp^{\bm \mu}_{k}(\Bar{\sigma}_{R}).
		\end{equation*}
		If additionally, $\HH^{1}(X(\Delta);\cC^{\bm r})_{k}=0$, then the equality holds. This result can be compared with the main result of \cite{schenck2018subdivision} on split subdivisions. 
	\end{Example}
	
	\section{Concluding remarks}\label{sec:conclusions}
	
	\subsection{Spline sheaves and Finite Element System (FES)}
	The framework of finite element systems (FES), introduced by Christiansen in \cite{christiansen2010fes} and subsequently developed with collaborators \cite{christiansen2016constructions,christiansen2018generalized}, provides a systematic approach to constructing compatible finite element spaces on cellular complexes. The framework has been extended to encompass minimal compatible systems, higher-order differential forms, smooth finite element complexes, and differential forms with values in vector bundles. 
	
	The theory of finite element systems also admits a natural sheaf-theoretic interpretation. As observed by Christiansen and Hu \cite{christiansen2023fes}, an FES can be formulated as a presheaf of cochain complexes on a cellular complex. Under an appropriate topology on the face poset, this gives rise to a complex of sheaves, with the global finite element complex identified with its complex of global sections. This is analogous to the sheaf-theoretic formulation of spline spaces, in which local polynomial pieces are glued through smoothness constraints. In particular, the extension property of finite element systems has a natural interpretation in terms of flasqueness of the associated sheaves. These connections suggest that techniques developed for finite element systems may be useful in studying extension problems and cohomological properties of spline sheaves.
	
	The sheaf-theoretic study of splines may also provide new insights into finite element systems and finite element exterior calculus. In particular, the algebraic description of smoothness constraints and the associated cohomological methods offer potential tools for constructing finite element complexes with higher-order continuity and analyzing their local-to-global properties. One possible direction is to investigate extension problems and characterize their obstructions using sheaf cohomology. Another is to study how exactness properties of smooth finite element complexes depend on the geometric realization of a mesh. More generally, sheaf-theoretic techniques, including Mayer–Vietoris sequences, may provide a systematic approach to deriving global properties of finite element complexes from local information.
	
	
	\subsection{Potential applications of Mayer-Vietoris sequences}
	
	\subsubsection*{A possible approach to the dimension-jump problem}
	A natural open problem is to characterize the dimension-jump locus for spline spaces on triangulations of fixed combinatorial type, that is, the set of geometric realizations for which the spline-space dimension exceeds its generic value. Understanding the structure of this locus and its dependence on the degree and smoothness parameters may shed further light on the interplay between the geometry of a triangulation and the algebraic properties of its spline spaces.
	
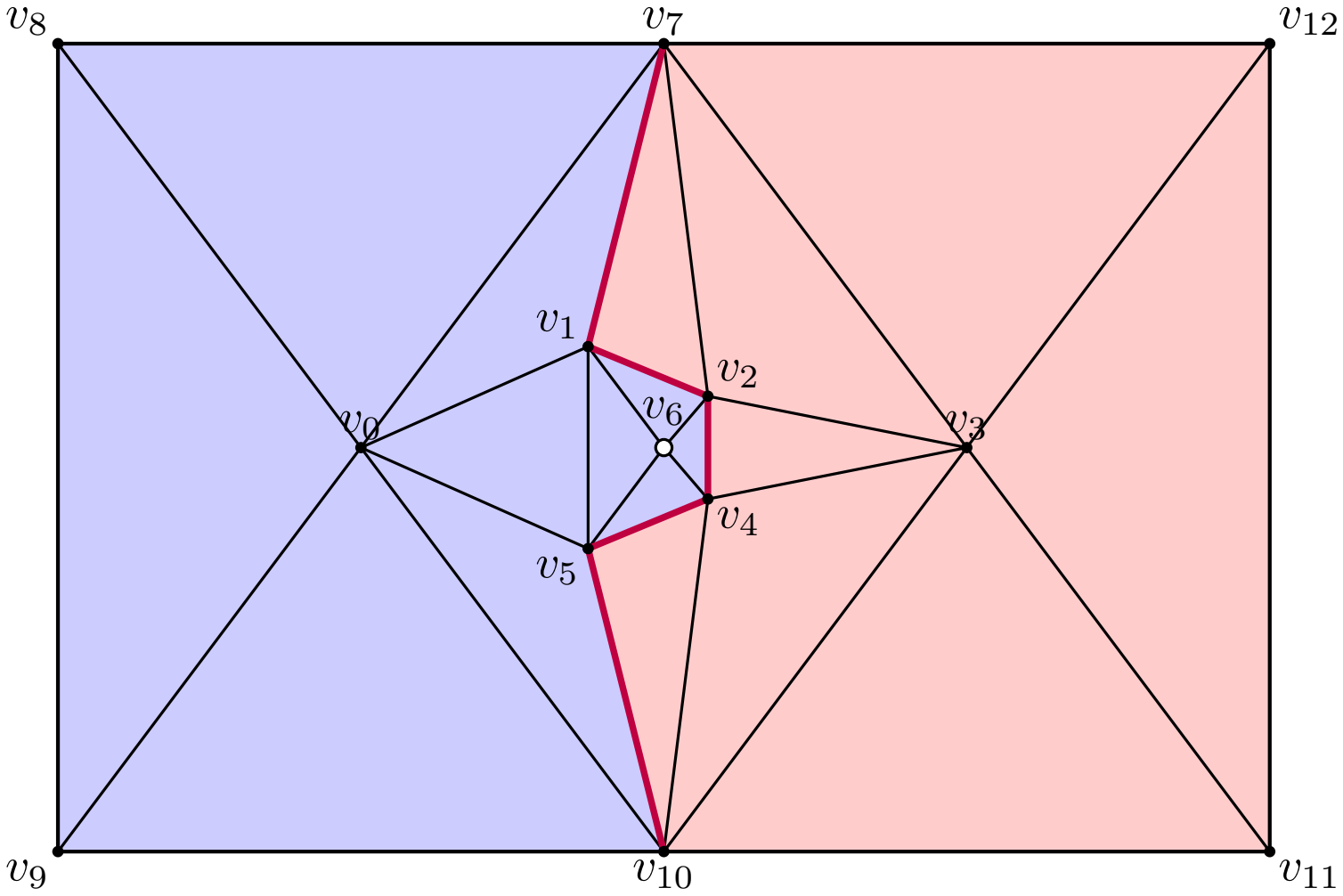
\begin{figure}[htbp]
		\centering
		\begin{tikzpicture}[
			scale=0.75,
			line width=0.6pt,
			line join=round,
			every node/.style={font=\small, inner sep=1.5pt}
			]
			\coordinate (v0) at (-3,0);
			\coordinate (v1) at ({-3/4},1);
			\coordinate (v2) at ({24/55},{28/55});
			\coordinate (v3) at (3,0);
			\coordinate (v4) at ({24/55},{-28/55});
			\coordinate (v5) at ({-3/4},-1);
			\coordinate (v6) at (0,0);
			
			\coordinate (v7)  at (0,4);
			\coordinate (v8)  at (-6,4);
			\coordinate (v9)  at (-6,-4);
			\coordinate (v10) at (0,-4);
			\coordinate (v11) at (6,-4);
			\coordinate (v12) at (6,4);
			
			\fill[blue!20]
			(v7) -- (v1) -- (v2) -- (v4) -- (v5) -- (v10)
			-- (v9) -- (v8) -- cycle;
			\fill[red!20]
			(v7) -- (v1) -- (v2) -- (v4) -- (v5) -- (v10)
			-- (v11) -- (v12) -- cycle;
			
			\draw[thick]
			(v7) -- (v8) -- (v9) -- (v10) -- (v11) -- (v12)
			-- cycle;
			
			\draw
			(v8) -- (v0) -- (v10)
			(v9) -- (v0) -- (v7)
			(v1) -- (v0) -- (v5)
			(v7) -- (v3) -- (v11)
			(v10) -- (v3) -- (v12)
			(v2) -- (v3) -- (v4)
			(v7) -- (v2)
			(v10) -- (v4)
			(v1) -- (v5)
			(v1) -- (v6) -- (v4)
			(v2) -- (v6) -- (v5);
			
			\draw[purple, line width=1.4pt]
			(v7) -- (v1) -- (v2) -- (v4) -- (v5) -- (v10);
			
			\foreach \i in {0,1,2,3,4,5,7,8,9,10,11,12}
			\fill (v\i) circle[radius=1.6pt];
			\draw[fill=white] (v6) circle[radius=2.3pt];
			
			\node[above]       at (v0)  {$v_0$};
			\node[above left]  at (v1)  {$v_1$};
			\node[above right] at (v2)  {$v_2$};
			\node[above]       at (v3)  {$v_3$};
			\node[below right] at (v4)  {$v_4$};
			\node[below left]  at (v5)  {$v_5$};
			\node[above=3pt]   at (v6)  {$v_6$};
			\node[above]       at (v7)  {$v_7$};
			\node[above left]  at (v8)  {$v_8$};
			\node[below left]  at (v9)  {$v_9$};
			\node[below]       at (v10) {$v_{10}$};
			\node[below right] at (v11) {$v_{11}$};
			\node[above right] at (v12) {$v_{12}$};
		\end{tikzpicture}
		\caption{Figure 1 in \cite{wu2026geometrydependentrankdefectc1}. We may cover it by the blue part $U$ and the red part $V$, whose intersection $Y$ is composed by the purple edges.}
		\label{fig:deng-wu-interface}
	\end{figure}

	Recent work by Wu and Deng \cite{wu2026geometrydependentrankdefectc1,wu2026dimensionlandscapebivariatec2} provides new examples of triangulations exhibiting interesting dimension-jump phenomena. In the $C^1$ cubic case, they exhibit a fixed combinatorial triangulation whose spline-space dimension increases from $33$ to $34$ at a special geometric realization, even though all interior vertices remain nonsingular (see \Cref{fig:deng-wu-interface}). For bivariate $C^2$ splines, they establish generic and universal dimension results in various degrees and construct further examples of geometry-dependent dimension jumps. 
	
	It would be interesting to investigate whether the Mayer--Vietoris sequence can provide a useful framework for understanding the dimension-jump loci in these examples. Taking \Cref{fig:deng-wu-interface} for example, one may cover the configuration by two parts $U$ and $V$, whose overlap $Y$ is composed by edges.
	
	It is known that 
	\begin{equation*}
		\HH^{1}(U;\cS^{r}) = \HH^{1}(V;\cS^{r}) = 0.
	\end{equation*}
	Therefore, the Mayer-Vietoris sequence gives
	\begin{equation*}
		0\to \HH^{0}(X;\cS^{r}_{k})\to \HH^{0}(U;\cS^{r}_{k})\oplus\HH^{0}(V;\cS^{r}_{k})\xrightarrow{\varphi}\HH^{0}(Y;\cS^{r}_{k})\to \HH^{1}(X;\cS^{r}_{k})\to 0.
	\end{equation*}
	Hence, the dimension-jump loci corresponds to when the rank of the matrix $\varphi$ drops.

	\subsubsection*{Dimension formula for generalized diamonds}
	In her Ph.D. thesis \cite{sirvent1990thesis}, Sirvent investigated the dimensions of trivariate spline spaces on \emph{diamonds}, a family of tetrahedral partitions formed by joining two \emph{oranges} along a common two-dimensional cell $C_n$, where each orange consists of $n$ tetrahedra sharing an interior edge. 
	
	\begin{figure}[htbp]
		\centering
		\begin{tikzpicture}[
			scale=0.7,
			line width=0.7pt,
			every node/.style={inner sep=2pt}
			]
			\coordinate (north) at ( 1.18, 4.16);
			\coordinate (south) at ( 0,   -4.54);
			\coordinate (v0)    at ( 0,    0);
			\coordinate (v1)    at (-3.36, 1.50);
			\coordinate (v2)    at (-1.48,-0.66);
			\coordinate (v3)    at ( 4.36, 0.26);
			
			\foreach \i in {0,1,2,3} {
				\draw (north) -- (v\i) -- (south);
			}
			
			\draw (v1) -- (v2) -- (v3) -- cycle;
			\draw (v0) -- (v1) (v0) -- (v2) (v0) -- (v3);
			
			\foreach \vertex in {north,south,v0,v1,v2,v3} {
				\fill (\vertex) circle[radius=2pt];
			}
			
			\node[above=2pt]       at (north) {$\mathrm{N}$};
			\node[below=2pt]       at (south) {$\mathrm{S}$};
			\node[right=3pt, fill=white, inner sep=0.8pt]
			at (v0) {$0$};
			\node[left=2pt]        at (v1) {$1$};
			\node[above left=1pt] at (v2) {$2$};
			\node[right=2pt]       at (v3) {$3$};
		\end{tikzpicture}
		\caption{The diamond configuration, as in \cite{sirvent1990thesis}.}
		\label{fig:diamond}
	\end{figure}
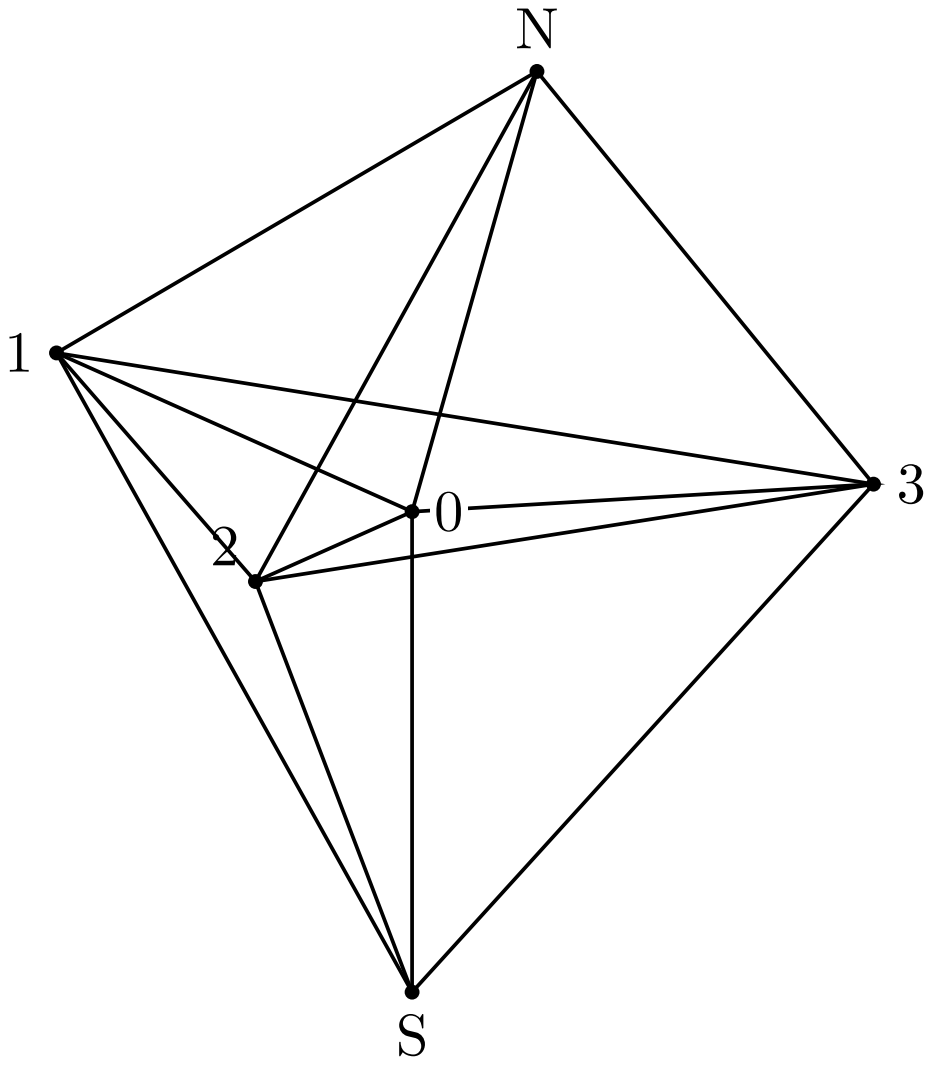
	
	For a diamond $D$ with $2n$ tetrahedra, she showed that if the two opposite vertices $N,S$ and the interior vertex $v_0$ of $C_n$ are collinear, then $S_d^r(D)$ admits a direct-sum decomposition into a spline space on one orange and a subspace of splines on the other satisfying vanishing conditions along $C_n$. When $C_n$ is additionally planar, this yields
	\[
	\dim \SSp_d^r(D)=\dim \SSp_d^r(D^+)+\dim \SSp_{d-r-1}^r(D^-),
	\]
	from which explicit dimension formulas were derived for all degrees $d$ and smoothness orders $r$. Sirvent also examined the dependence of the dimension on the geometry of the partition. In particular, under suitable nondegeneracy assumptions, she established the uniform upper bound $\dim S_2^1(D)\leq 11$, independent of the number of tetrahedra, and conjectured that the dimension is generically $10$. In contrast, for fully symmetric diamonds, the dimension of $S_2^1(D)$ grows linearly with the number of tetrahedra, illustrating the strong influence of geometric degeneracies on spline dimensions.
	
	In \cite{sorokina2024oranges}, the authors considered a generalization of oranges, and established a formula that relates the dimension of a generalized orange with its projection. Similarly, we may consider the \emph{generalized diamonds}, which is the $n$-dimensional analogue of diamonds. Like in the case of diamonds, we are interested in the influence of geometry on spline dimensions. Because a generalized diamond is the union of two generalized oranges, whose intersection is another generalized orange, it makes sense to study the spline space for the generalized diamonds by the Mayer-Vietoris sequence, based on results of \cite{sorokina2024oranges}.
	
	\subsection{Relation to the spline site of Stoltz}
	\label{subsec:stoltz-outlook}
	
	In a recent preprint, Stoltz \cite{stoltz2026} associates to a finite diagram of modules a spline site and a Yoneda spline sheaf whose global sections form the limit of the diagram. The open sets of the site are the subgraphs of an auxiliary incidence graph \cite[Proposition~4.2]{stoltz2026}. For a finite graph $G$ with edge ideals, write $\HH^i_{\mathrm{St}}(G)$ for the cohomology of this sheaf. Stoltz \cite[Theorems~4.5 and~4.9]{stoltz2026} shows that it is computed by a two-term complex whose differential sends vertex labels to their differences modulo the corresponding edge ideals. Its kernel is the module of generalized splines, its cokernel is $\HH^1_{\mathrm{St}}(G)$, and $\HH^i_{\mathrm{St}}(G)=0$ for $i>1$. When the coefficient ring is a polynomial ring over a field and the edge ideals are principal, the spline module is free precisely when $\HH^1_{\mathrm{St}}(G)$ has projective dimension at most two after localization at every maximal ideal \cite[Corollary~8.4]{stoltz2026}.
	
	Stoltz \cite[\S~9]{stoltz2026} asks how this first cohomology group relates to the homology of the Billera--Schenck--Stillman complex and to classical spline dimension formulas. To examine this question, let $\Delta$ be a finite triangulation of a planar region homeomorphic to a closed disk, and let $G$ be its dual graph. Write $\BSS^{\bm r}(\Delta)_\bullet$ for the Billera--Schenck--Stillman complex.
	As Stoltz observes \cite[discussion following Theorem~4.9]{stoltz2026}, the reduced complex for $G$ is precisely $\BSS^{\bm r}(\Delta)_{2}\xrightarrow{\partial_{2}}\BSS^{\bm r}(\Delta)_{1}$, up to choices of orientation. Both constructions therefore recover the same spline module in cohomological degree zero.
	
	In the full face poset of $\Delta$, the incidences between interior
	edges and interior vertices determine the next differential $\partial_1$.
	In cohomological degree one, the inclusion $\ker \partial_1\subseteq \BSS^{\bm r}(\Delta)_1$ induces a natural injection
	\begin{equation*}
		\HH_1(\BSS^{\bm r}(\Delta))\hookrightarrow\HH^1_{\mathrm{St}}(G).
	\end{equation*}
	For each interior vertex $v$, the incident triangles, taken in cyclic order, determine a cycle $G_v$ in the dual graph. The $v$-component of $\partial_1$ is the signed sum of the edge labels along $G_v$ after projection to $\sfS/\Tilde{\idealJ}(v;\bm r)$. Can we characterize the image of this injection by restricting cohomology classes to the cycles $G_v$? We plan to study this question in a separate paper, together with its higher-dimensional analogue for dual cycles around interior faces of codimension two.
	
	\bibliographystyle{amsalpha}

\end{document}